\documentclass[11pt,reqno]{amsart}
\usepackage{CJK} 
\usepackage{manfnt} 
\usepackage{hyperref}
\usepackage[english]{babel}
\usepackage{amsfonts}
\usepackage{amsmath}
\usepackage{amssymb}
\usepackage{amscd}
\usepackage{graphicx}
\usepackage[shortlabels]{enumitem}
\usepackage{latexsym}
\usepackage{color}
\usepackage{comment}
\usepackage{epsfig}
\usepackage{amsopn}
\usepackage{tikz-cd}
\usepackage{xypic}
\usepackage{mathrsfs}
\usepackage{array}
\usepackage[usenames,dvipsnames]{pstricks}
\usepackage{epsfig}
\usepackage{pst-grad} 
\usepackage{pst-plot} 
\usepackage[space]{grffile} 
\usepackage{etoolbox} 
\makeatletter 
\patchcmd\Gread@eps{\@inputcheck#1 }{\@inputcheck"#1"\relax}{}{}
\makeatother

\newcommand{\ch}{\textup{ch}}
\newcommand{\gr}{\textup{gr}}
\newcommand{\Hom}{\textup{Hom}}
\newcommand{\ext}{\textup{ext}}
\newcommand{\Ext}{\textup{Ext}}

\newcommand{\sh}[1]{\mathcal{#1}}

\hypersetup{pdfpagemode=UseNone}
\usepackage{booktabs}
\usepackage{longtable}
\theoremstyle{plain}
\newtheorem{lemma}{Lemma}[section]
\newtheorem*{theorem*}{Theorem}
\newtheorem*{lemma*}{Lemma}
\newtheorem*{proposition*}{Proposition}
\newtheorem*{conjecture*}{Conjecture}
\newtheorem*{corollary*}{Corollary}
\newtheorem*{problem*}{Problem}
\newtheorem{theorem}[lemma]{Theorem}
\newtheorem{conjecture}[lemma]{Conjecture}
\newtheorem{corollary}[lemma]{Corollary}
\newtheorem{proposition}[lemma]{Proposition}

\theoremstyle{definition}
\newtheorem{definition}[lemma]{Definition}

\newtheorem{remark}[lemma]{Remark}

\begin{document}

\date{\today}

\author[X. Wang]{Xingkai Wang}
\address{Department of Mathematics, The Pennsylvania State University, University Park, PA 16802, USA}
\email{xzw11@psu.edu}


\title{Reducibility of Brill-Noether loci on $\mathbb{P}^2$}

\begin{abstract}
Brill-Noether theory plays a significant role in the study of curves and their moduli. In contrast, it is more difficult to study the cohomological behavior of vector bundles on surfaces. Coskun, Huizenga and Raha recently obtained a sharp upper bound on the number of sections of a $\mu$-semistable sheaf on $\mathbb{P}^2$ and proved that the Brill-Noether locus with deficiency at most $\alpha:=\lfloor\mu\rfloor+1$ is irreducible when nonempty. 

In this paper, we give a sufficient criterion for an extension of two sheaves on $\mathbb{P}^2$ to be $\mu$-semistable. Under numerical hypotheses on the rank and slope, we classify the possible images of the canonical evaluation map for semistable sheaves with deficiency at most $2\alpha$ and use this classification to study the components of Brill-Noether loci. For $\chi\ll0$ and suitable ranks and slopes, we show that every nonempty Brill-Noether locus with deficiency $\alpha\leq\delta<2\alpha$ is irreducible. When the deficiency is exactly $2\alpha$, we show that the Brill-Noether locus is reducible for a wide range of $(r,\mu,\chi)$ with either two or three components, depending on the slope. 
\end{abstract}
\maketitle

\setcounter{tocdepth}{1}
\tableofcontents

\section{Introduction}\label{sec:intro}

The classical Brill-Noether theory dates back to the 19th century. It studies the cohomology jumping behavior of line bundles on a curve $X$, which describes the possible embeddings of a curve into a projective space $\mathbb{P}^n$. On a genus $g$ curve, the cohomological behavior of a general degree $d$ line bundle is completely determined by the pair $(g,d)$ (see \cite{gh80,laz,Gie82,EH}). More generally, the Brill-Noether loci for higher rank bundles on a general curve have also been studied extensively (see \cite{gm09, new22} for surveys).

When the dimension of the underlying space $X$ increases, the cohomological behaviors of vector bundles (and more generally, torsion-free sheaves) become much more difficult to understand, and there is no uniform classification so far. However, much progress has been made in recent years when the underlying space $X$ is a surface, see \cite{GH94, CH18, CH20, CHN24, CNY23, CNY24, LZ24, gll}. In particular, when $X=\mathbb{P}^2$, the celebrated weak Brill-Noether theorem by G\"ottsche and Hirschowitz \cite{GH94} ensures that the general stable bundle has at most one nonzero cohomology group, so that it makes sense to study the cohomology jumping loci.

More recently, in \cite{chr}, Coskun, Huizenga and Raha found an upper bound for the number of independent global sections of a sheaf $E$ (see Proposition \ref{thebound}), which will be denoted by $\beta(E)$, that depends only on the numbers $r$, $\mu$ and $\alpha:=\lfloor\mu\rfloor+1$. For any semistable sheaf $E$, we will call the number $\delta:=\beta(E)-h^0(E)$ the \textbf{deficiency} of $E$. Assuming $\chi\ll0$, it was shown in \cite{chr} that the Brill-Noether locus $B^{\beta-\delta}\subset M(r,\mu,\chi)$ of sheaves with deficiency at most $\delta$ is either empty or the whole moduli space when $\delta< \alpha$, and it is irreducible when $\delta=\alpha$. 

The main method of studying the Brill-Noether loci is to realize the sheaves $E\in B^{\beta-\delta}$ as extensions of two simpler sheaves. There is a canonical way of expressing a sheaf $E$ as an extension using the canonical evaluation map \[\textup{ev}:H^0(E)\otimes \sh{O}_{\mathbb{P}^2}\to E.\] Let $F$ and $T$ be the image and cokernel, respectively, of $\textup{ev}$. Then we may present $E$ as the extension \[0\to F\to E\to T\to 0.\]   If a general extension \[0\to F\to E\to T\to 0\] is semistable, then there is a rational map from the space $\mathfrak{E}(T,F)$ that parametrizes all such extensions to the Brill-Noether locus $B^{\beta-\delta}$, which allows us to study the dimension and the components of $B^{\beta-\delta}$. Determining the semistability of an arbitrary sheaf on an arbitrary surface is often very difficult. However, we will prove the following result. 

\begin{theorem}[Theorem \ref{stabilityofextension}]
    Over $\mathbb{P}^2$, let $S$ be a general extension of general Harder-Narasimhan gradings $\{\gr_1,\hdots, \gr_k\}$, where each $\gr_i$ is not strictly semi-exceptional, $r_i=r(\gr_i)$ and $d_i=c_1(\gr_i)$. Let $B:=T(-b)$, where $T$ is a pure sheaf of dimension 1 that has rank 1 on an irreducible curve $D$, and $b\gg0$ (depending on the choice of $S$ and $T$). Then, if $S$ is locally free along $D$, a general torsion-free extension \[0\to S\to E\to B\to 0\] is $\mu$-semistable if the following property is satisfied: \begin{equation*}
        \tag{P}
        \frac{\deg D+\sum_{i=j+1}^{k}d_i}{\sum_{i=j+1}^{k}r_i}>\frac{d_j}{r_j}\textup{ for all }1\leq j<k. 
    \end{equation*} In particular, a general extension of $B$ by a general stable $S$ is $\mu$-semistable.
\end{theorem}

As long as the numerical property is satisfied, much of the geometry of the Brill-Noether locus will be determined by the possible choices of $F$ and $T$, as well as the space $\mathfrak{E}(T,F)$. When the deficiency is at most $2\alpha$, there are very strict constraints on $F$. More explicitly, we will prove the following theorem regarding the possible choices of $F$.

\begin{proposition}[Proposition \ref{classifi}]
    Suppose $E\in M(r,c_1,\chi)$ is a semistable sheaf with $\mu(E)>1$, with deficiency $\delta\leq 2\alpha$. Also suppose that $r\geq2$, and $c_1\not\equiv 0,1,2\mod r$. Let $F$ be the image of the canonical evaluation map in $E$. Then $F$ satisfies one of the following:
    \begin{enumerate}[(i)]
        \item $F$ is $\mu$-semistable with $c_1(F)=c_1$ and deficiency $\delta$;
        \item $F$ is prioritary with $c_1(F)=c_1-1$ and deficiency $\delta-\alpha$;
        \item when $\delta=2\alpha$, $F$ can also be in the form $F=S\oplus \sh{O}(\alpha-2)^m$ with $c_1(F)=c_1-2$, where $S$ is a twisted Steiner bundle. 
    \end{enumerate}
\end{proposition}

Assuming $\chi\ll0$, the first case, in fact, never arises. When $\mu(E)<1$, there is one more possibility, which is described in Remark \ref{ng}. Either way, we will show that when only type (ii) sheaves exist, they belong to the same irreducible component. 

\begin{proposition}[Corollary \ref{extendingchr}]
    Let $\mu=\alpha-1+\frac{a}{r}$, where $1\leq a<r$ and $\gcd(r,c_1)=1$. Suppose either $\alpha\geq2$, or $\alpha=1$ and $a\geq3$. When $\alpha\leq\delta<2\alpha$ and $\chi\ll0$, the Brill-Noether locus $B^{\beta-\delta}$ is irreducible if it is nonempty. 
\end{proposition}
    
On the other hand, if the deficiency is exactly $2\alpha$, we may determine the reducibility of the Brill-Noether locus $B^{\beta-2\alpha}$ using the classification of the image of the canonical evaluation map. 
\begin{theorem}[Theorem \ref{main}]
    Suppose that $r\geq2$, $c_1>0$, $\gcd(r,c_1)=1$ and $\chi\ll0$. Let $a\in\mathbb{N}$ be such that $\mu=\frac{c_1}{r}=\alpha-1+\frac{a}{r}$, and suppose $\varphi-1<\frac{a-2}{r}<\frac{a}{r}<1$ (here, $\varphi$ is the golden ratio). Let $B^{\beta-2\alpha}\subset M(r,\mu,\chi)$ be the
    Brill-Noether locus with deficiency at most $2\alpha$. Then 
    \begin{enumerate}
        \item if $\alpha\geq2$, $B^{\beta-2\alpha}$ has two components $\overline{B}^{\beta-2\alpha}_{(ii)}$ and $\overline{B}_{(iii)}$;
        \item if $\alpha=1$, $B^{\beta-2\alpha}$ has three components $\overline{B}^{\beta-2}_{(ii)}$, $\overline{B}_{(iii)}$, and $\overline{B}_{ng}$.
    \end{enumerate}
\end{theorem}

We wish to remark that there is nothing special about the number $2\alpha$, other than the fact that it is the first deficiency that allows for multiple choices for the type of $F$. Moreover, the numerical conditions stated in the theorem only serve to make the dimension computation more convenient. If we allow for even higher deficiency, there will be more possible types of $F$. Then, Theorem \ref{stabilityofextension} will ensure that the extensions are semistable under certain conditions, so they will provide, potentially, more components in the Brill-Noether locus. The argument presented in Section \ref{6} seems to suggest that the different configurations will often provide different irreducible components, and \cite{gll} showed that the locus $B^r$ can be reducible. Therefore, it is natural to make the following conjecture. 

\begin{conjecture}
    For every integer $n\geq 2$, there exist $r\geq 2$, $\mu>0$ and $\alpha:=\alpha(\mu)$ such that the following holds: for every integer $\delta$ with $n\alpha\leq\delta<(n+1)\alpha$ where $\beta-\delta\geq r$, the Brill-Noether locus $B^{\beta-\delta}\subset M(r,\mu,\chi)$ has at least $n$ irreducible components for $\chi\ll0$.
\end{conjecture}

\noindent \textbf{Organization of the paper.} In Section \ref{2}, we will recall the basic facts regarding moduli spaces of sheaves. In Section \ref{3}, we will develop the main technical tool and prove the semistability of extensions. In Section \ref{4}, we will show that for $\delta\leq 2\alpha$, the subsheaf $F$ must satisfy certain constraints, and classify all possible types of $F$. In Section \ref{5}, we will classify the potential components in $B^{\beta-\delta}$ for $\delta\leq 2\alpha$, using the classification of $F$. In Section~\ref{6}, we compute the dimensions of the potential components and show that, under the hypotheses of Theorem~\ref{main}, the Brill-Noether locus $B^{\beta-2\alpha}\subset M(r,\mu,\chi)$ has exactly two components when $\alpha\geq 2$ and three components when $\alpha=1$.

\medskip

\noindent \textbf{Acknowledgments.} The author thanks his advisor, Jack Huizenga, for many enlightening discussions and for carefully reading an earlier draft of this paper.

\medskip

\noindent \textbf{AI Disclosure.} The author used OpenAI's ChatGPT to check arguments and calculations,
locate references, and edit the exposition. He also discussed with
ChatGPT the deformation arguments in Proposition~\ref{nested} and the
non-containment arguments in Theorem~\ref{main}. The author takes
responsibility for the final results.

\section{Preliminary results}
\label{2}
In this section, we will collect some of the basic facts and definitions regarding the moduli space of sheaves on a polarized variety. For proofs and more details, we refer the reader to \cite{LeP}, \cite{HL}, and \cite{CHN24}. Throughout the paper, we work over $\mathbb{C}$.
For a torsion-free coherent sheaf $E$, we denote its
rank by $r(E)$, its $i$th Chern class by $c_i(E)$,
and its Chern character by $\ch(E)$.
Throughout the paper, we will use $\sh{O}_X$ to denote
the structure sheaf of a scheme $X$, and use $\sh{O}$
only for the structure sheaf of $\mathbb{P}^2$. On $\mathbb{P}^2$, we write $H$ for the hyperplane
class and identify Chern classes and Chern characters
with their numerical coefficients in the basis
$1,H,H^2$.

For a sheaf $E$ on a polarized variety $(X,H)$, we write  $E(t):=E\otimes\sh{O}_X(tH)$. For coherent sheaves $A$ and $B$ on a smooth projective
variety $X$, we write
\[
    h^i(A):=\dim_{\mathbb{C}}H^i(A),
    \quad
    \ext^i(A,B):=\dim_{\mathbb{C}}\Ext^i_X(A,B),
\]
and define the Euler pairing by $\chi(A,B):=\sum_{i\geq0}(-1)^i\ext^i(A,B)$.
For a closed immersion $i:Y\hookrightarrow X$, we
will occasionally identify a coherent sheaf on $Y$
with its pushforward to $X$, when there is no ambiguity.

\subsection{Slope Stability} Let $E$ be a torsion-free coherent sheaf on an $n$-dimensional polarized variety $(X,H)$. The \textbf{slope} of $E$ is defined as \[\mu_{H}(E):=\frac{c_1(E)\cdot H^{n-1}}{r(E)H^n}.\] The sheaf $E$ is \textbf{$\mu$-(semi)stable} if for all proper subsheaves $F\subset E$ of smaller rank, we have \[\mu(F)\underset{(-)}{<}\mu(E).\]From the definition, it is clear that if there exists some $k\in \mathbb{Z}$ such that the restriction of a torsion-free sheaf $E$ to a general divisor of the linear system $|kH|$ is semi-stable, then the sheaf $E$ is $\mu$-semistable. We also define the \textbf{discriminant} of $E$ by
\[
    \Delta(E):=\frac{c_2(E)}{r(E)}
    -\frac{r(E)-1}{2r(E)^2}c_1(E)^2.
\]

\subsection{Gieseker stability} Let $E$ be a pure $d$-dimensional sheaf on an $n$-dimensional polarized variety $(X,H)$. The \textbf{Hilbert polynomial} $P_E(m)$ and the \textbf{reduced Hilbert polynomial} $p_E(m)$ are defined by \[P_E(m)=\chi(E(mH))=\sum_{i=0}^d a_i\frac{m^i}{i!},\quad p_E(m):=\frac{P_E(m)}{a_d}.\] In particular, when $X$ is integral and $d=n$, the leading coefficient $a_d=r(E)H^n$. The sheaf $E$ is \textbf{Gieseker (semi)stable} if for all proper nonzero subsheaves $F\subset E$ and $m\gg0$, we have \[p_F(m)\underset{(-)}{<}p_E(m).\] When we say a sheaf $E$ is (semi)stable, we always mean Gieseker (semi)stable. For torsion-free sheaves, \[\mu\textup{-stable}\implies \textup{stable}\implies \textup{semistable}\implies \mu\textup{-semistable}.\] When $X$ is a curve, $\mu$-(semi)stability coincides with Gieseker (semi)stability. 

Every pure coherent sheaf $E$ admits a unique \textbf{Harder-Narasimhan filtration} \[0=E_0\subset E_1\subset \cdots \subset E_k=E,\] such that the gradings $\gr_i:=E_i/E_{i-1}$ are semistable, and that for $m\gg0$, \[p_{\gr_1}(m)>\cdots >p_{\gr_k}(m).\] We write $\mu_{\max}(E)=\mu(\gr_1)$ and $\mu_{\min}(E)=\mu(\gr_k)$. Moreover, for any semistable $E$, there exists a \textbf{Jordan-H\"{o}lder filtration}, where the gradings are stable sheaves with the same reduced Hilbert polynomial as $E$. Two semistable sheaves are \textbf{S-equivalent} if they admit isomorphic Jordan-H\"older gradings.

\subsection{Moduli Space}For a polarized variety $(X,H)$, Gieseker \cite{Gie} and Maruyama \cite{mar} constructed the projective moduli spaces $M_{X,H}(\mathbf{v})$, which parametrize the S-equivalence classes of semistable sheaves on $X$ with Chern character $\mathbf{v}$. When $X$ is a curve (respectively, surface), for convenience, we will record the Chern character by the rank $r$ and the degree $d$ (respectively, the rank $r$, the slope $\mu$, and the Euler characteristic $\chi$). We mainly consider the moduli spaces $M(r,d)=M_{C,H}(r,d)$ for an elliptic curve $C$, and the moduli spaces $M(r,\mu,\chi)=M_{\mathbb{P}^2,\sh{O}(1)}(r,\mu,\chi)$ for $\mathbb{P}^2$ (equivalently, we may specify $r$, $c_1$ and $c_2$). We will drop the subscript when there is no ambiguity about the underlying space and the polarization. 

In particular, vector bundles on elliptic curves were studied extensively by Atiyah in \cite{aty} (also, see the exercises in \cite{LeP}). A semistable vector bundle $E$ over a polarized elliptic curve $(C,H)$ is stable if and only if $\gcd(r,d)=1$, so the stability of the vector bundles in the moduli space $M(r,d)$ is completely determined by the coprimality of $r$ and $d$. If $\gcd(r,d)=1$, then the determinant map $\det:M(r,d)\to \textup{Pic}^{d}(C)$ is an isomorphism. 

\subsection{Prioritary sheaves}
A torsion-free sheaf $E$ on $\mathbb{P}^2$ is called
\textbf{prioritary} if $\Ext^2(E,E(-1))=0$. For a Chern character $\mathbf{v}$, we denote by
$\sh{P}(\mathbf{v})$ the irreducible moduli stack of prioritary
sheaves with Chern character $\mathbf{v}$. Every semistable torsion-free sheaf is prioritary. 

\subsection{Global Generation} Let $E$ be a torsion-free coherent sheaf on a scheme $X$, then there is a canonical evaluation morphism \[\textup{ev}: H^0(E)\otimes \sh{O}_X\to E.\] 
\begin{enumerate}
    \item If $\textup{ev}$ is surjective, then $E$ is \textbf{globally generated}.
    \item If the cokernel of $\textup{ev}$ is torsion, then $E$ is \textbf{generically globally generated}.
    \item If the cokernel of $\textup{ev}$ is supported on a subscheme of dimension at most 0, then $E$ is \textbf{globally generated in codimension 1}.
\end{enumerate}

\subsection{Brill-Noether loci}
Let $M^s(r,\mu,\chi)\subset M(r,\mu,\chi)$ denote
the locus of stable sheaves. For an integer $k\geq0$,
the \textbf{Brill-Noether locus} is defined by
\[
    B^k(r,\mu,\chi):=
    \{[E]\in M^s(r,\mu,\chi):h^0(E)\geq k\}.
\]
It is a closed subset of $M^s(r,\mu,\chi)$ by upper
semi-continuity. When $\gcd(r,c_1)=1$, every semistable
sheaf is stable, so $B^k(r,\mu,\chi)$ is a closed subset
of $M(r,\mu,\chi)$. We will write $B^k$ when the
invariants are fixed. 

\subsection{Bound on sections}
The following are the results obtained in \cite{chr}. They provided a sharp upper bound for the number of independent global sections of a torsion-free sheaf on $\mathbb{P}^2$.
\begin{proposition}[\protect{\cite[Corollary~3.3]{chr}}]
    \label{thebound}
    Let $E$ be a torsion-free sheaf on $\mathbb{P}^2$ with rank $r$ and slope $\mu\geq-1$, and let $\alpha=\lfloor\mu\rfloor+1$. Suppose that $\alpha-2\leq\mu_{\min}(E)\leq\mu_{\max}(E)<\alpha$. Then, \[h^0(E)\leq\beta= r\alpha\left(\mu-\frac{1}{2}\alpha+\frac{3}{2}\right).\]
\end{proposition}

\begin{remark}
    If one replaces the term $\alpha$ in Proposition \ref{thebound} by $\lfloor\mu_{\max}(E)\rfloor+1$, the result still holds.  
\end{remark}

\begin{proposition}[\protect{\cite[Theorem~4.1]{chr}}]
    \label{gglemma}
    Let $E$ be a $\mu$-semistable sheaf on $\mathbb{P}^2$ of rank $r$, slope $\mu\geq0$, and deficiency $\delta$. 
    \begin{enumerate}
        \item If $\delta<\alpha$, then $H^1(E)=0$ and $E$ is globally generated. 
        \item If $\delta=\alpha$ and $E$ is globally generated in codimension 1, then $H^1(E)=0$ and $E$ is actually globally generated.
    \end{enumerate}
\end{proposition}

\begin{corollary}
    \label{ggcod1lemma}
    Let $E$ be a torsion-free sheaf on $\mathbb{P}^2$ of rank $r$ and slope $\mu\geq0$, such that \[\alpha-1\leq \mu_{\min}(E)\leq\mu_{\max}(E)<\alpha.\] Suppose that $E$ is globally generated in codimension 1 and that $h^0(E)\geq\beta -\alpha$. Then $E$ is globally generated and $H^1(E)=0$.
\end{corollary}

\begin{proof}
    We explain how to adapt the proof of \cite[Theorem~4.1]{chr}.
    Since all Harder--Narasimhan factors $\gr_i$ have slopes in
    $[\alpha-1,\alpha)$, we have
    \[
        \beta(E)=\sum_i\beta(\gr_i),
        \qquad
        0\leq\sum_i\delta(\gr_i)\leq\delta(E).
    \]
    Thus, if $\delta(E)<\alpha$, each $\gr_i$ is globally generated
    with $H^1(\gr_i)=0$ by Proposition \ref{gglemma}.
    The same conclusions hold for $E$.

    Now suppose $E$ is locally free and follow the induction on
    $\alpha$ in \cite[Proposition~4.7]{chr}. When $\alpha=1$,
    the required vanishing $H^0(E(-1))=0$ follows from
    $\mu_{\max}(E)<1$. For $\alpha>1$, set
    $\kappa=h^1(E(-1))-h^1(E)$. The restriction sequence to a
    line gives
    \[
        \delta(E(-1))=\delta(E)-\kappa.
    \]
    If $\kappa\geq2$, then $\delta(E(-1))<\alpha-1$.
    Since the Harder-Narasimhan slopes of $E(-1)$ lie in $[\alpha-2,\alpha-1)$,
    the preceding paragraph gives $H^1(E(-1))=0$, contradicting
    $\kappa\geq2$. Hence $\kappa\leq1$, and the remainder of
    the proof of \cite[Proposition~4.7]{chr} gives $H^1(E)=0$.

    The argument of \cite[Corollary~4.8]{chr} then proves global
    generation; the required $H^2$ vanishings follow from
    $\mu_{\min}(E)\geq0$. Finally, modifications at points
    preserve the Harder-Narasimhan slopes, so the proof of
    \cite[Proposition~4.9]{chr} extends the result to
    torsion-free sheaves.
\end{proof}

\subsection{Steiner bundles}
We will provide a brief overview of Steiner bundles on $\mathbb{P}^2$, and refer the reader to \cite{Dre86} and \cite{bra}. Steiner bundles serve both as an extreme case where the bound for sections is achieved, and as a special case where the Harder-Narasimhan filtration is explicitly known.

\begin{definition}
    A sheaf $E$ arising as a cokernel of a map \[0\to \sh{O}_{\mathbb{P}^2}(-1)^{a}\xrightarrow[]{M}\sh{O}^{a+r}\to E\to 0\] is called a \textbf{Steiner sheaf}, with rank $r$ and slope $\mu=\frac{a}{r}$. A \textbf{twisted Steiner sheaf} is a sheaf of the form \[0\to \sh{O}(k-1)^{a}\xrightarrow[]{M}\sh{O}(k)^{a+r}\to E\to 0,\] which has slope $\mu=k+\frac{a}{r}$.
\end{definition}
For a general matrix $M$ of linear forms and $r\geq 2$, the Steiner sheaf $E$ defined by \[0\to \sh{O}(-1)^{a}\to \sh{O}^{a+r}\to E\to0 \] is, in fact, a bundle. We will refer to such $E$ as a \textbf{Steiner bundle}. Moreover, a general Steiner bundle $E$ is $\mu$-stable if $\mu(E)>\varphi-1$, where $\varphi=\frac{1+\sqrt{5}}{2}$ is the golden ratio. 

If instead $\mu(E)<\varphi-1$, then the only stable Steiner bundles are the exceptional bundles $\sh{F}_i$, for $i\in\mathbb{N}$, called the \textbf{Fibonacci bundles}. In particular, $\sh{F}_0=\sh{O}$, $\sh{F}_1=T_{\mathbb{P}^2}(-1)$, and the subsequent Fibonacci bundles arise via a mutation \[0\to \sh{F}_{i-1}\to \Hom(\sh{F}_{i-1},\sh{F}_i)^{*}\otimes \sh{F}_i\to \sh{F}_{i+1}\to 0.\]
Let $f_i$ be the Fibonacci sequence with $f_0=0$, then \[r(\sh{F}_i)=f_{2i+1}, \quad \mu(\sh{F}_i)=\frac{f_{2i}}{f_{2i+1}}, \quad \chi(\sh{F}_i)=\beta(\sh{F}_i).\] For any general Steiner bundle $E$ with $\mu(E)<\varphi-1$, there exists $i\in\mathbb{N}$ such that \[\mu(\sh{F}_i)\leq \mu(E)<\mu(\sh{F}_{i+1}),\quad  E\cong 
\sh{F}_i^m\oplus \sh{F}_{i+1}^n\] for some $m,n\in\mathbb{N}$. The two direct sums of Fibonacci bundles are exactly the Harder-Narasimhan gradings of $E$. Finally, we have the following results.

\begin{proposition}[\protect{\cite[Corollary~5.6]{chr}}]
    \label{steinerlemma}
    Let $E$ be a torsion-free sheaf with rank $r$ and slope $\mu\geq0$ which has $\alpha-2< \mu_{\min}(E)\leq \mu_{\max}(E)<\alpha$ and $h^0(E)=\beta$. Then $E$ is a twisted Steiner bundle of the form \[0\to \sh{O}(\alpha-2)^{a}\to \sh{O}(\alpha-1)^{r+a}\to E\to 0,\] where $0\leq a<r$.
\end{proposition}

\section{Semistability of extensions}
\label{3}
In \cite{raha}, Raha proved the semistability of general extensions of two stable sheaves on del Pezzo surfaces under some coprimality conditions, by restricting the extension sheaf to a general elliptic curve. In this section, we will adopt a similar strategy to prove a stronger result that applies to a wider range of cases. In particular, we aim to prove the following theorem. 

\begin{theorem}
    \label{stabilityofextension}
    Over $\mathbb{P}^2$, let $S$ be a general extension of general Harder-Narasimhan gradings $\{\gr_1,\hdots, \gr_k\}$, where each $\gr_i$ is not strictly semi-exceptional, $r_i=r(\gr_i)$ and $d_i=c_1(\gr_i)$. Let $B:=T(-b)$, where $T$ is a pure sheaf of dimension 1 that has rank 1 on an irreducible curve $D$, and $b\gg0$ (depending on the choice of $S$ and $T$). Then, if $S$ is locally free along $D$, a general torsion-free extension \[0\to S\to E\to B\to 0\] is $\mu$-semistable if the following property is satisfied: \begin{equation}
        \tag{P} \label{propp}
        \frac{\deg D+\sum_{i=j+1}^{k}d_i}{\sum_{i=j+1}^{k}r_i}>\frac{d_j}{r_j}\textup{ for all }1\leq j<k. 
    \end{equation} In particular, a general extension of $B$ by a general stable $S$ is $\mu$-semistable.
\end{theorem}

We will call the condition described above Property \ref{propp}. Note that although we claim that a general torsion-free extension $E$ is semistable, it is not always the case that there exists a torsion-free extension at all. To prove the result, we start by generalizing \cite[Theorem~6.1]{raha}, which proves the semistability of general extensions of stable bundles on an elliptic curve $C$.

\begin{proposition}
    \label{ecextstableprop}
    Let $C$ be a polarized elliptic curve. Let $A$ be a semistable bundle with distinct Jordan-H\"{o}lder factors. Let $B$ be a stable bundle, such that $\mu(A)<\mu(B)$. Let $V$ be a general extension \[0\to A\to V\to B\to 0.\] Then, $V$ is a general semistable bundle with determinant $\det A\otimes\det B$. 
\end{proposition}

\begin{proof}
    This is a direct generalization of \cite[Theorem~6.1]{raha}, where the vector bundle $A$ is assumed to be stable. In the original proof, the stability of $A$ is only used to prove the injectivity of the boundary map $\delta: \Hom(A,A)\to \Ext^1(B,A)$, induced by a general extension $V$. Suppose instead that $A$ has distinct Jordan-H\"{o}lder factors $\{J_1,\hdots,J_k\}$. Since $A$ is over an elliptic curve, $A$ splits into a direct sum $A\cong \bigoplus_{i=1}^kJ_i$. Therefore, a general extension $V$ induces an extension class \[v\in\Ext^1(B,A)\cong \bigoplus_{i=1}^k\Ext^1(B,J_i),\] where the vector $v=(v_1,\hdots,v_k)\in\bigoplus_{i=1}^k\Ext^1(B,J_i)$ has nonzero coordinates. 
    
    Since $\Hom(A,A)\cong \bigoplus_{i=1}^k\Hom(J_i,J_i)$ where $\Hom(J_i,J_i)\cong \mathbb{C}$, the boundary map $\delta$ takes the form \[\delta:(u_1,\hdots, u_k)\mapsto (v_1,\hdots,v_k)\smile (u_1,\hdots,u_k),\] where $(v_1,\hdots,v_k)\smile (u_1,\hdots,u_k)=(v_1\smile u_1,\hdots, v_k\smile u_k)$ as $\Hom(J_i,J_j)=0$ for $i\neq j$. The cup product in each coordinate induces a map $v_i\smile-:\Hom(J_i,J_i)\to \Ext^1(B,J_i)$. Since $\Hom(J_i,J_i)\cong \mathbb{C}$, $v_i\smile u_i=0$ only when $u_i=0$, so $\ker\delta=0$. Therefore, $\delta$ is injective.
\end{proof}

In the moduli stack of vector bundles on $C$ with a fixed determinant, a general semistable bundle $A$ will have distinct Jordan-H\"{o}lder factors. In the rest of this section, when we say a bundle on a curve $C$ is \textbf{JH-general}, we mean that it has distinct Jordan-H\"{o}lder factors. In particular, the conclusion in Proposition \ref{ecextstableprop} is that $V$ is JH-general, since $V$ will be general in the stack with fixed determinant.

We will now give a lemma that allows us to perform step-by-step extension, which will be useful for the proof of Theorem \ref{stabilityofextension}.
For a given short exact sequence $0\to P\to R\to Q\to0$, we write
$[R]\in\Ext^1(Q,P)$ for its extension class.
\begin{lemma}
\label{ellcurveextlemma}
    Let $C$ be a smooth projective curve. Let $U$, $V$, $W$ be
    coherent sheaves on $C$. Then, for a general extension class
    $[U']\in\Ext^1(V,U)$ and a general extension class
    $[E]\in\Ext^1(W,U')$, there exists a general extension class
    $[W']\in\Ext^1(W,V)$ such that the induced class
    $[E]\in\Ext^1(W',U)$ is also general.
\end{lemma}

\begin{proof}
    Let $\mathfrak{F}$ be the stack of filtrations
    $U\subset U'\subset E$, with fixed identifications
    $U'/U\cong V$ and $E/U'\cong W$. Setting
    $W'=E/U$, every such filtration gives the following
    commutative diagram:
    
    \[ \begin{tikzcd}
         & 0\arrow[swap]{d} & 0 \arrow[swap]{d} &  & \\%
         & U \ar[equal]{r} \arrow[swap]{d} & U  \arrow[swap]{d} & &  \\%
        0\arrow{r}  & U' \arrow{r} \arrow[swap]{d} & E \arrow{r} \arrow[swap]{d} & W \arrow{r}  \ar[equal]{d}& 0 \\%
        0\arrow{r} & V \arrow{r}\arrow[swap]{d} & W' \arrow{r}\arrow[swap]{d}  & W \arrow{r}  & 0 \\
        &0 & 0 &  & \\
    \end{tikzcd}
    \]
    
    Write $\mathfrak{E}(Q,P)$ for the stack of short exact
    sequences $0\to P\to R\to Q\to0$. The left column and the bottom row of the diagram above define the morphisms
    \[
        p:\mathfrak{F}\to\mathfrak{E}(V,U),
        \qquad
        q:\mathfrak{F}\to\mathfrak{E}(W,V).
    \]
    The fiber of $p$ over the sequence representing $[U']$ is
    $\mathfrak{E}(W,U')$, and the fiber of $q$ over the
    sequence representing $[W']$ is $\mathfrak{E}(W',U)$.

    Since $C$ is a smooth curve, all $\Ext^2$ vanish.
    Consequently, both projections are relative vector
    bundle stacks, locally presented as quotients of
    vector bundles, and are smooth and surjective.
    Since the extension stacks and the fibers of both
    projections are all irreducible, $\mathfrak{F}$
    is irreducible. Both orders of taking general extensions therefore
    describe a general point of $\mathfrak{F}$. Passing to the smooth surjective atlases given
    by $\Ext^1$ spaces for the bases
    and individual fibers proves the claim.
\end{proof}
\begin{remark}
\label{transrmk}
    By exactly the same proof, we can show the analogous result for the ``top right" diagram below. Let $[W']\in\Ext^1(W,V)$ be a general extension class, and suppose that $[E]\in\Ext^1(W',U)$ is general. Then, under the same assumptions, there exists a general extension class $[U']\in\Ext^1(V,U)$ such that the induced class $[E]\in\Ext^1(W,U')$ is also general.
    
    \[ \begin{tikzcd}
         & 0\arrow[swap]{d} & 0 \arrow[swap]{d} & 0 \arrow[swap]{d}  & \\%
         0\arrow{r} & U \arrow{r} \ar[equal]{d}& U' \arrow{r} \arrow[swap]{d} & V \arrow{r} \arrow[swap]{d} & 0 \\%
        0\arrow{r}  & U \arrow{r} & E \arrow{r} \arrow[swap]{d} & W' \arrow{r}  \arrow[swap]{d}& 0 \\%
        & & W \ar[equal]{r} \arrow[swap]{d}  & W \arrow[swap]{d}  &  \\
        & & 0 & 0 & \\
    \end{tikzcd}
    \]  
\end{remark}

\begin{corollary}
    \label{semextbysem}
    Let $C$ be a polarized elliptic curve. Let $A$ be a JH-general semistable bundle. Let $B$ be a JH-general semistable bundle such that $\mu(A)<\mu(B)$. Let $V$ be a general extension \[0\to A\to V\to B\to 0.\] Then, $V$ is a JH-general semistable bundle with determinant $\det A\otimes\det B$. 
\end{corollary}

\begin{proof}
    We will prove the corollary by induction on the length $l(B)$ of the Jordan-H\"{o}lder filtration of $B$. The case where $B$ is stable is already shown in Proposition \ref{ecextstableprop}. Assume now that the result is true for $l=n$, and suppose that $B$ has $n+1$ Jordan-H\"{o}lder gradings, with the last grading being $\gr_{n+1}$. Then, $B$ is of the form \[0\to B'\to B\to \gr_{n+1}\to 0,\] where $B'$ is JH-general and semistable, with $l(B')=n$. Since $\gr_{n+1}$ is distinct from every Jordan-H\"{o}lder factor of $B'$, Serre duality gives $\Ext^1(\gr_{n+1},B')\cong\Hom(B',\gr_{n+1})^*=0$. Thus $[B]$ is the unique extension class and is general. For all $[B'']\in\Ext^1(\gr_{n+1},B')$, the exact sequence \[0=\Hom(\gr_{n+1},A)\to \Hom(B'',A)\to \Hom(B',A)=0\] implies that $\Hom(B'',A)=0$. Then, by Remark \ref{transrmk}, for a general extension class $[E]\in\Ext^1(B,A)$, the induced class $[E]\in\Ext^1(\gr_{n+1},A')$ is also general, where $[A']\in\Ext^1(B',A)$ is general. By the induction hypothesis, $A'$ is a JH-general semistable bundle, and $\gr_{n+1}$ is a stable bundle with $\mu(\gr_{n+1})=\mu(B)>\mu(A')$ since $\mu(A')$ is a weighted average of $\mu(A)$ and $\mu(B)$. By Proposition \ref{ecextstableprop}, the middle term $E$ of a general extension class $[E]\in\Ext^1(\gr_{n+1}, A')$ is JH-general and semistable. 
    
    Since $\mu(A'^*\otimes \gr_{n+1})>0$, the Riemann-Roch theorem implies that \[\ext^1(\gr_{n+1}, A')= h^0(A'^*\otimes \gr_{n+1})\geq \chi(A'^*\otimes \gr_{n+1})=\deg(A'^*\otimes \gr_{n+1})>0,\] so the open subspace of semistable extensions is indeed nonempty.  
\end{proof}

\begin{proposition}
\label{ellipsemiprop}
     Let $s\in \textup{Pic}(C)$ be a degree $d$ divisor on the elliptic curve $C$. Let $S$ be a general semistable bundle in the moduli space $M(r,s)$ with fixed determinant $s$. Let $Z$ be a collection of $n$ points. Then, a general extension $E$ of the form \[0\to S\to E\to \sh{O}_Z\to 0\] is a JH-general semistable bundle. 
\end{proposition}
    
\begin{proof}
    Note that if $S$ is a line bundle, then a general extension $E$ will also be a line bundle, which is automatically stable. Hence, we assume $r(S)\geq2$. Since we are working over an elliptic curve $C$, a general extension $E$ will be torsion-free. Since the semistability of an extension in $\Ext^1(\sh{O}_Z,S)$ is equivalent to the semistability of an extension in $\Ext^1(\sh{O}_Z,S\otimes L)$ for any line bundle $L$, we may assume that $d\geq0$. Let $t\in\textup{Pic}^{d+1}(C)$ be any divisor with degree $d+1$, then the divisor $s-t\in\textup{Pic}^{-1}(C)$. The determinant map gives an isomorphism $\det:M(r-1,-1)\to \textup{Pic}^{-1}(C)$, so there exists a stable bundle $S'=\det^{-1}(s-t)$. By Serre duality, \[\Ext^1(\sh{O}_C(t), S')\cong H^1(S'(-t))\cong H^0(S'^*(t))^*.\] The Riemann-Roch theorem shows that \[\chi(S'^*(t))=(r-1)\deg t-\deg S'=(r-1)(d+1)+1>0,\] which implies that $\Ext^1(\sh{O}_C(t),S')\cong H^0(S'^*(t))^*\neq 0$. By Proposition \ref{ecextstableprop}, the nontrivial extensions in $\Ext^1(\sh{O}_C(t), S')$ form a complete family of sheaves with fixed determinant equal to $s=\det S$. Since $S$ is general in $M(r,s)$, we may assume that $S$ is a general extension of the form \[0\to S'\to S\to \sh{O}_C(t)\to 0.\] Lemma \ref{ellcurveextlemma} implies that $E$ is also a general extension of the form \[0\to S'\to E\to \sh{O}_C(t+Z)\to 0,\] since the middle term of a general extension class in $\Ext^1(\sh{O}_Z, \sh{O}_C(t))$ is isomorphic to $\sh{O}_C(t+Z)$. Applying Proposition \ref{ecextstableprop} again, we see that $E$ is a JH-general semistable bundle. 
\end{proof}

\begin{proposition}
    \label{generalhnellip}
    Let $A$ be a general extension of semistable bundles $\{\gr_1,\cdots, \gr_k\}$ that are all general in the moduli stacks with fixed determinants. Let $r_i:=r(\gr_i)$ and $d_i:=d(\gr_i)$. Let $Z$ be a collection of $n$ points on $C$. Then, a general extension \[0\to A\to E\to \sh{O}_Z\to 0\] is a JH-general semistable bundle if \[\frac{n+\sum_{i=j+1}^{k}d_i}{\sum_{i=j+1}^{k}r_i}>\frac{d_j}{r_j}\textup{ for }1\leq j<k.\]
\end{proposition}

\begin{proof}
    The claim is proved by induction on $k$. When $k=1$, $A$ is a general semistable sheaf, and the result holds due to Proposition \ref{ellipsemiprop}. 
    
    Suppose now that the result is true for $k\leq m$, and consider the case $k=m+1$. Let $A'$ be the cokernel of the inclusion $\gr_1\hookrightarrow A$. By Lemma \ref{ellcurveextlemma}, the extension $E$ is also a general extension \[0\to \gr_1\to E\to B\to 0 ,\] where $B$ is a general extension of $\sh{O}_Z$ and $A'$. On a curve, a general extension $B$ will be torsion-free. By the induction hypothesis, $B$ will be a JH-general semistable sheaf in the stack with fixed determinant. The constraint on the slopes implies that $\mu(B)>\mu(\gr_1)$.  By Corollary \ref{semextbysem}, a general extension $E$ is then a JH-general semistable bundle.
\end{proof}

In order to apply the previous results to sheaves on surfaces, we need to know that a general extension of sheaves on the surface $X$ restricts to a general extension of bundles on $C$. To this end, we will first give the following technical lemma, proving that we can naturally identify the extensions $\Ext^1_X(B,i_*A)$ on $X$ with extensions $\Ext^1_C(i^*B,A)$ on $C$. It should be quite clear that they have the same dimension as vector spaces, but we need to invoke methods from the derived category to show that there is a natural isomorphism between the two spaces. 

\begin{lemma}
    \label{derivedlemma}
   Let $X$ be a smooth projective surface with a very ample line bundle $\sh{O}_X(1)$. Let $i:C\to X$, $j:D\to X$ be inclusions of two curves of degree $d_1$ and $d_2$, respectively, and suppose that they intersect only at a collection of points $Z$. Let $V$ be a torsion-free sheaf on $X$ that is locally free on $C$, and let $A:=i^*V$ on $C$ be the pullback of $V$. Let $B:=T(-b)$ on $X$, where $T$ is a pure torsion sheaf of dimension 1 supported on $D$. Then, there is a natural isomorphism\[\Ext^1_X(B,i_*A)\cong \Ext^1_C(i^*B, A).\] 
\end{lemma}

\begin{proof}
    Consider the spectral sequence
\[
    E_2^{p,q}
    =H^p\!\left(X,\mathcal{E}xt_X^q(B,i_*A)\right)
    \Longrightarrow \Ext_X^{p+q}(B,i_*A).
\]
    Since $\sh{H}om_X(B,i_*A)=0$, there is a natural isomorphism \[\Ext^1_X(B,i_*A) \cong H_X^0(\sh{E}xt_X^1(B, i_*A)).\] Since $\sh{H}om_C(i^*B,A)=0$, we also have a natural isomorphism \[\Ext^1_C(i^*B, A)\cong H_C^0(\sh{E}xt^1(i^*B,A)). \]
    Since $i:C\to X$ is a closed subvariety and $\sh{E}xt_X^1(B, i_*A)$ is supported on $C$, there is a natural isomorphism \[H_X^0(\sh{E}xt_X^1(B, i_*A))\cong H_C^0(i^*\sh{E}xt_X^1(B, i_*A)).\] 

    In the derived category $D^b(C)$,  since $i$ is a morphism of projective schemes and $B$ is a sheaf on $X$, there exists a natural isomorphism \[Li^*\sh{RH}om_X(B, i_*A)\cong \sh{RH}om_C\left(Li^*B, Li^*i_*A\right).\] For a reference, see \cite[Section~3.3]{Huy}, page 85.
    In particular, we have \begin{equation}\label{theisom}
        \sh{H}^1\left(Li^*\sh{RH}om_X(B, i_*A)\right)\cong \sh{H}^1\left(\sh{RH}om_C\left(Li^*B, Li^*i_*A\right)\right).
    \end{equation}
    The cohomology sheaf on the left of (\ref{theisom}) is computed by the spectral sequence \begin{equation}\label{eq1}
        E_2^{p,q}=L^{-p}i^*\sh{E}xt^q_X(B, i_*A)\implies \sh{H}^{p+q}\left(Li^*\sh{RH}om_X(B, i_*A)\right).
    \end{equation}
    Applying the functor $\sh{H}om(-,i_*A)$ to a locally free resolution of $B$ given by \[0\to W_1\to W_2\to B\to 0,\] we obtain the long exact sequence \[\sh{E}xt^1_X(W_1, i_*A)\to \sh{E}xt^2_X(B, i_*A)\to \sh{E}xt^2_X(W_2, i_*A).\] By \cite[Propositions~III.6.3 and III.6.7]{Hart}, \[\sh{E}xt^1_X(W_1, i_*A)\cong \sh{E}xt^1(\sh{O}_X,i_*A\otimes W_1^*)= 0,\]\[\sh{E}xt^2_X(W_2, i_*A)\cong \sh{E}xt^2(\sh{O}_X,i_*A\otimes W_2^*)=0,\] which forces $\sh{E}xt^2_X(B, i_*A)=0$. Moreover, since the supports of $B$ and $i_*A$ intersect only at points, $\sh{H}om(B,i_*A)=0$ as well. Since only $\sh{E}xt^1_X(B, i_*A)$ is nonzero, the spectral sequence (\ref{eq1}) degenerates on the second page, and \[\sh{H}^{1}\left(Li^*\sh{RH}om_X(B, i_*A)\right)\cong i^*\sh{E}xt^1_X(B, i_*A).\]

    Applying the functor $Li^*$ to the exact sequence for $B$, we obtain the exact sequence \[0=L^1i^*W_2\to L^1i^*B\to i^*W_1\to i^*W_2\to i^*B\to 0.\] Observe that $L^1i^*B$ must be a rank 0 subsheaf of the locally free sheaf $i^*W_1$. Therefore, $L^1i^*B=0$. On the curve $C$, since $B$ is a sheaf, all $L^ni^*B$ vanish for $n>1$. Therefore, $Li^*B\cong i^*B$ in $D^b(C)$. The cohomology sheaf on the right of (\ref{theisom}) is then computed by the spectral sequence \begin{equation}\label{eq2}
        F_2^{p,q}=\sh{E}xt^p_C(i^*B,L^{-q}i^*i_*A)\implies \sh{H}^{p+q}\left(\sh{RH}om_C(i^*B,Li^*i_*A)\right).
    \end{equation}

    Applying the functor $Li^*$ to the exact sequence \[0\to V(-C)\to V\to i_*A\to 0,\] we obtain the exact sequence \[0=L^1i^*V\to L^1i^*i_*A\to i^*V(-C)\to i^*V\xrightarrow[]{\alpha} i^*i_*A\to 0.\]

    Note that $i^*i_*A\cong A\cong i^*V$, so the surjective map $\alpha:i^*V\to i^*i_*A$ is, in fact, an isomorphism. Therefore, the sheaf $L^1i^*i_*A\cong i^*V(-C)\cong A\otimes \sh{O}_C(-C)$ is torsion-free. Since $i^*B$ is torsion on $C$, we must have $\sh{H}om(i^*B,A\otimes \sh{O}_C(-C))=0$. Therefore, the only non-vanishing term in the spectral sequence (\ref{eq2}) that contributes to degree 1 is $\sh{E}xt^1_C(i^*B,A)$. The spectral sequence degenerates in the second page, and $\sh{H}^{1}\left(\sh{RH}om_C(i^*B,Li^*i_*A)\right)\cong\sh{E}xt^1_C(i^*B,A)$.

    Note that all the isomorphisms given above are natural. Combining them, we see that there is a natural isomorphism \[ i^*\sh{E}xt^1_X(B, i_*A)\cong \sh{H}^1\left(Li^*\sh{RH}om_X(B, i_*A)\right)\cong \sh{H}^1\left(\sh{RH}om_C\left(Li^*B, Li^*i_*A\right)\right)\cong \sh{E}xt^1_C(i^*B,A),\] and thus there is a natural isomorphism \[\Ext^1_X(B,i_*A)\cong H_X^0(\sh{E}xt_X^1(B, i_*A))\cong H_C^0(i^*\sh{E}xt_X^1(B, i_*A))\cong H^0_C(\sh{E}xt^1_C(i^*B,A))\cong \Ext^1_C(i^*B,A).\]
\end{proof}

\begin{corollary}
    \label{restrictioncoro}
    Let $C,D\subset X$ be as in Lemma~\ref{derivedlemma}, and let $S$ be a torsion-free sheaf on the smooth polarized surface $(X,L)$, locally free along both $C$ and $D$. Let $T$ be a pure torsion sheaf of dimension 1 supported on $D$, and let $B:=T(-b)$ for $b\gg0$. Then, a general extension \[0\to S\to E\to B\to 0\] restricts to a general extension \[0\to S|_C\to E|_C\to B|_C\to 0.\]
\end{corollary}

\begin{proof}
    By Lemma \ref{derivedlemma}, there is a natural isomorphism $\Ext_X^1(B,S|_C)\cong \Ext_C^1(B|_C,S|_C)$. The restriction of an extension in $\Ext^1_X(B,S)$ to $C$ is given by the map \[\Ext^1_X(B,S)\to\Ext_X^1(B,S|_C)\cong \Ext_C^1(B|_C,S|_C),\]  which fits in the exact sequence \[\Ext^1_X(B,S)\xrightarrow[]{\phi}\Ext_X^1(B,S|_C)\to \Ext^2_X(B,S(-C)).\] We wish to show that the map $\phi$ is surjective, so it suffices to show that $\Ext^2_X(B,S(-C))=0$.

    By Serre duality, \[\Ext^2_X(B,S(-C))\cong \Hom_X(S,B(C+K_X))^*\cong\Hom_X(S,T(-b'))^*,\] where $b'=b-C-K_X$. 
    
    If $S$ is locally free on $X$, then $\Hom_X(S,T(-b'))\cong H^0_X(S^*\otimes T(-b'))\cong H^0_D(S^*|_D\otimes T(-b'))$, which vanishes as $b'\gg0$.
    
    If not, taking the double dual, there is an exact sequence \[0\to S\to S^{**}\to Q\to 0,\] where $Q$ is a zero-dimensional sheaf supported away from $D$. Then, the functor $\Hom(-,T(-b'))$ induces the exact sequence \[0=\Hom(Q,T(-b'))\to \Hom(S^{**},T(-b'))\to \Hom(S,T(-b'))\to \Ext^1(Q,T(-b'))=0,\] so $\Hom_X(S^{**},T(-b'))\cong\Hom_X(S,T(-b'))$, where we apply the same argument as before. 
\end{proof}

\begin{remark}  
    \label{remark1}
    Note that the condition $b\gg0$ is needed to ensure that $\Hom(S,T(-b'))=0$. If we assume that $S$ is globally generated, then there is a surjective map $\sh{O}_X^h\to S$ given by the canonical evaluation map for $S$. For any nonzero map $S\to T(-b')$, the composition $\sh{O}_X^h\to S\to T(-b')$ will also be nonzero. Since $\Hom(\sh{O}_X,T(-b'))\cong H^0(T(-b'))$, the vanishing of $H^0(T(-b'))$ will imply that $\Hom(S,T(-b'))=0$. In particular, when $C\in|-K_X|$ and $T\cong \sh{O}_D$, the sufficient condition is that $b\geq1$. Therefore, when considering extensions \[0\to S\to E\to \sh{O}_D(-B)\to 0\] with stable $S$, it suffices to assume $\deg B\geq1$.
\end{remark}

\begin{proof}[Proof of Theorem \ref{stabilityofextension}]   
    Since $S$ is singular only in dimension 0, it is locally free along a general elliptic curve $C$. By Corollary \ref{restrictioncoro}, a general extension $E$ restricts to a general extension \[0\to S|_C\to E|_C\to B|_C\to 0.\] Since $C$ is general, we may assume that $C$ intersects $D$ only at a collection of points $Z$, and so $B|_C\cong \sh{O}_Z$. By \cite[proof of Lemma~6.3]{raha}, a general stable sheaf on $X$ restricts to a JH-general semistable sheaf on $C$. Take the Jordan-H\"{o}lder filtration of $\gr_i$, then each of the factors restricts to a JH-general semistable bundle with the same slope. Since the choices of $\gr_i$ are general, the $\gr_i|_C$'s consist of distinct Jordan-H\"{o}lder gradings, so their extension $\gr_i|_C$ is again a JH-general semistable bundle on $C$ (the assumption that they are not strictly semi-exceptional is necessary so that the moduli spaces contain stable sheaves). Since $\Hom(\gr_i,\gr_{i+1})=0$, by the proof of \cite[Lemma~6.2]{raha}, the bundle $S|_C$ arises as a general extension of the $\gr_i|_C$'s. By Proposition \ref{generalhnellip}, the extension $E|_C$ is semistable. Since this is true for a general $C$, the extension $E$ is $\mu_{-K_X}$-semistable. 
\end{proof}

\begin{corollary}
    \label{notorsionextension}
    Over $\mathbb{P}^2$, let $A$ be a general extension of general Harder-Narasimhan gradings $\{\gr_1,\hdots, \gr_k\}$ that are not strictly semi-exceptional. Let $B$ be a general semistable sheaf in its moduli space with $\chi(B)\ll0$. Then, a general extension \[0\to A\to E\to B\to 0\] is $\mu$-semistable if \begin{equation}
        \tag{Q} \label{propq}
        \frac{c_1(B)+\sum_{i=j+1}^{k}d_i}{r(B)+\sum_{i=j+1}^{k}r_i}>\frac{d_j}{r_j}\textup{ for all }1\leq j\leq k. 
    \end{equation} 
\end{corollary}

\begin{proof}
    The proof will be basically the same as for Theorem \ref{stabilityofextension}. In this case, instead of Corollary \ref{restrictioncoro}, \cite[Lemma~6.2]{raha} proves that the restriction of $E$ onto an elliptic curve is a general extension of $B|_C$ by $A|_C$. Then, following the proof of Proposition \ref{generalhnellip}, we obtain the result.
\end{proof}

\begin{remark}
    \label{remark2}
    As we have seen in Remark \ref{remark1}, when $S$ is a general globally generated stable sheaf on $X$ and $B$ is a line bundle on the curve $D$, the assumption $b\geq1$ is enough for a general torsion-free extension $E$ to be $\mu$-semistable.
\end{remark}

Note that everything here works on a del Pezzo surface $X$ except where we used the proof of \cite[Lemma~6.2]{raha}. In the case of $\mathbb{P}^2$, their assumption $\chi\ll0$ can be bypassed since (1) the moduli space of sheaves on $\mathbb{P}^2$ is irreducible, and (2) we have $\Hom(\gr_i,\gr_{i+1})=0$. On $X$, we lose irreducibility without the $\chi$ assumption, in which case a general extension on $X$ may not restrict to a general extension on $C$. Nevertheless, if $S$ is itself a general semistable sheaf, then there is no need to invoke \cite[Lemma~6.2]{raha}, and we may obtain the following: 
\begin{theorem}
   Let $X$ be a del Pezzo surface with the anti-canonical polarization. Let $S$ be a general stable sheaf in its moduli space. Let $B:=T(-b)$, where $T$ is a pure sheaf of dimension 1 that has rank 1 on an irreducible curve $D$, and $b\gg0$ (depending on the choice of $S$ and $T$). Suppose that a general member of $|-K_X|$ meets $D$ transversely in the smooth locus of $D$. Then, if $S$ is locally free along $D$, a general torsion-free extension \[0\to S\to E\to B\to 0\] is $\mu_{-K_X}$-semistable.
\end{theorem}
    
\section{The image of the canonical evaluation map}
\label{4}
Let $E$ be a generically globally generated semistable sheaf of rank $r$ and slope $\mu\geq0$. Let
$F\subset E$ be the image of the canonical evaluation map
$H^0(E)\otimes\sh{O}\to E$. The goal of this section is to classify
the possible images $F$ when the deficiency of $E$ is at most $2\alpha$.

Write $P(\mu)=\alpha\left(\mu-\frac{1}{2}\alpha+\frac{3}{2}\right)$,
so that Proposition~\ref{thebound} gives $h^0(E)\leq rP(\mu)$.
The next lemma gives a lower bound for $P(\mu)-P(\mu')$.
In the proof of Lemma~\ref{priorsub}, we use this bound to show that
the only possible Harder-Narasimhan factor of $F$ with slope below $\alpha-2$ must have rank one. We then show that this is impossible and give the bound $\alpha-2\leq \mu_{\min}(F)\leq \mu_{\max}(F)<\alpha$.

\begin{lemma}
    \label{slopeestimate}
     Let $\mu>\mu'$ be nonnegative rational numbers, and let $k:=\alpha(\mu)-\alpha(\mu')$. Then, \[ P(\mu')<P(\mu)-(k-1)\alpha+\frac{1}{2}(k^2-3k).\]
\end{lemma}

\begin{proof}
    Since $\mu\geq\alpha-1$ and $\mu'<\alpha(\mu')=\alpha-k$, we have
    \[
        P(\mu)\geq\frac{\alpha(\alpha+1)}{2},
        \qquad
        P(\mu')<\frac{(\alpha-k)(\alpha-k+3)}{2}.
    \]
    Subtracting gives the claim.
\end{proof}

\begin{lemma}
    \label{priorsub}
    Let $E$ be a semistable sheaf with rank $r\geq2$, slope $\mu\geq 0$, $\alpha(\mu)=\alpha$, $h^0(E)>0$, and deficiency $\delta\leq 2\alpha$. Let $F$ be the image of the canonical evaluation map of $E$ and let $T$ be the cokernel. Then, the sheaf $F$ is prioritary with $\alpha-2\leq \mu_{\min}(F)\leq \mu_{\max}(F)<\alpha$.
\end{lemma}

\begin{proof}
    Let $\mu_{\max}(F)=\mu'$. By semistability, $\mu'\leq\mu$,
    so $\alpha(\mu')\leq\alpha$. Fixing any $k\geq2$, let $M$ be the
    quotient of $F$ consisting of the Harder-Narasimhan gradings
    $\gr_i$ of $F$ with $\mu(\gr_i)<\alpha-k$, and suppose that
    $M\neq0$, $r(M)=r''$, and $\mu_{\max}(M)=\mu''$.
    Let $K$ be the kernel with rank $r'$.
    Since $M$ is globally generated, $0\leq\mu''<\alpha-k$. Lemma~\ref{slopeestimate} implies that
    \[
        P(\mu'')
        < P(\mu)-(k-1)\alpha+\frac{1}{2}(k^2-3k).
    \]
    Since $h^0(F)\leq h^0(K)+h^0(M)$, applying Proposition~\ref{thebound} to the Harder-Narasimhan factors gives
    \[
    \begin{aligned}
        rP(\mu)-\delta
        &\leq r'P(\mu)+r''P(\mu'')\\
        &<r'P(\mu)+r''\left(P(\mu)-(k-1)\alpha
            +\frac{1}{2}(k^2-3k)\right)\\
        &\leq rP(\mu)-r''\left((k-1)\alpha
            -\frac{1}{2}(k^2-3k)\right).
    \end{aligned}
    \]
    Hence,
    \[
        r''<\frac{\delta}
        {(k-1)\alpha-\frac{1}{2}(k^2-3k)}.
    \]

    When $k=2$, we have $r''<2\alpha/(\alpha+1)$, and when $k=3$,
    we have $r''<1$. Since $r''$ is a positive integer, the first
    bound forces $r''=1$ and the second is impossible. Therefore, for
    $k=2$, $M$ must be a rank one torsion-free sheaf with slope
    exactly $\alpha-3$, i.e. $M\cong I_Z(\alpha-3)$ for some
    zero-dimensional subscheme $Z\subset\mathbb{P}^2$.
    Moreover, since $F$ is globally generated and
    $M\cong I_Z(\alpha-3)$ is a quotient of $F$,
    $I_Z(\alpha-3)$ must also be globally generated.
    In particular, $\alpha\geq3$.

    Suppose $r(F)<r$. Since $r(M)=1$, we have $r'\leq r-2$, and
    $M\cong I_Z(\alpha-3)$ gives $h^0(M)\leq\binom{\alpha-1}{2}$. Thus
    \[
        rP(\mu)-\delta\leq h^0(K)+h^0(M)
        \leq (r-2)P(\mu)+\binom{\alpha-1}{2}.
    \]
    Hence $2P(\mu)\leq 2\alpha+\binom{\alpha-1}{2}<\alpha(\alpha+1)$
    since $\alpha\geq3$, whereas $\mu\geq\alpha-1$ gives
    $2P(\mu)\geq\alpha(\alpha+1)$. Therefore $r(F)=r$ and $r'=r-1$.

    We now have the following inequality
    \[
        r\alpha\left(\mu-\frac{1}{2}\alpha+\frac{3}{2}\right)-\delta
        \leq (r-1)\alpha\left(
        \frac{c_1-c_1(T)-\alpha+3}{r-1}
        -\frac{1}{2}\alpha+\frac{3}{2}\right)
        +\frac{1}{2}(\alpha-1)(\alpha-2).
    \]
    Rearranging and using $\delta\leq2\alpha$ gives
    \[
        c_1(T)\leq\frac{\delta+1}{\alpha}\leq2+\frac{1}{\alpha}.
    \]

    Since $c_1(T)$ is a nonnegative integer and $\alpha\geq3$,
    we see that $c_1(T)=0,1,2$. However, note that
    \[
        c_1(T)+\alpha-3\leq\alpha-1\leq\mu,
    \]
    which implies that the subsheaf $K$ destabilizes $E$
    unless $\mu=\alpha-1$ and $c_1(T)=2$.
    Therefore, when $\mu\neq\alpha-1$, we must have
    $\alpha-2\leq\mu_{\min}(F)\leq\mu_{\max}(F)<\alpha$.
    In particular, $F$ is prioritary.

    Suppose now that $\mu=\alpha-1$ and
    $M\cong I_Z(\alpha-3)$. By the preceding argument,
    $c_1(T)=2$ and $\mu(K)=\mu(E)$, so $K$ is
    $\mu$-semistable. Moreover,
    \[
        h^0(K)\geq h^0(E)-h^0(M)
        \geq (r-1)\binom{\alpha+1}{2}-1.
    \]
    Thus $\delta(K)\leq1<\alpha$, and
    Proposition \ref{gglemma} gives $H^1(K)=0$.
    Since $\mu(K)=\alpha-1>0$, we also have $H^2(K)=0$.
    Therefore,
    \[
        \frac{\chi(K)}{r-1}
        =\frac{h^0(K)}{r-1}
        \geq\frac{(r-1)\frac{1}{2}\alpha(\alpha+1)-1}{r-1}
        =\binom{\alpha+1}{2}-\frac{1}{r-1}.
    \]
    Furthermore,
    \[
        1=r''<
        \frac{\delta}{(k-1)\alpha-\frac{1}{2}(k^2-3k)}
        =\frac{\delta}{\alpha+1}.
    \]
    Then, since $\alpha\geq3$, we have $\delta\geq4$, and
    \[
        \frac{\chi(E)}{r}
        \leq\frac{h^0(E)}{r}
        =\binom{\alpha+1}{2}-\frac{\delta}{r}
        <\binom{\alpha+1}{2}-\frac{1}{r-1}
        \leq\frac{\chi(K)}{r-1},
    \]
    which contradicts the semistability of $E$.
    Therefore, this case never arises.
\end{proof}

\begin{proposition}
\label{classifi}
    Suppose $E\in M(r,c_1,\chi)$ is a generically globally generated semistable sheaf, with deficiency $\delta\leq 2\alpha$. Also suppose that $r\geq2$, and $c_1\not\equiv0,1,2\mod r$. Let $F$ be the image of the canonical evaluation map in $E$. Then $F$ satisfies one of the following:
    \begin{enumerate}[(i)]
        \item $F$ is $\mu$-semistable with $c_1(F)=c_1$ and deficiency $\delta$;
        \item $F$ is prioritary with $c_1(F)=c_1-1$ and deficiency $\delta-\alpha$;
        \item when $\delta=2\alpha$, $F$ can also be in the form $F=S\oplus \sh{O}(\alpha-2)^m$ with $c_1(F)=c_1-2$, where $S$ is a twisted Steiner bundle. 
    \end{enumerate} We say that $E$ is of \textbf{type (i)}, \textbf{type (ii)}, or \textbf{type (iii)} according to which of the three cases holds for $F$.
\end{proposition}

\begin{proof}
By Lemma \ref{priorsub}, we know that
$\alpha-2\leq\mu_{\min}(F)\leq\mu_{\max}(F)<\alpha$.
Let $T$ be the cokernel of $F\hookrightarrow E$, and write
$\mu':=\mu(F)$ and $\alpha':=\alpha(F)$.
Let $\gr_i$ be the Harder--Narasimhan factors of $F$, with
$r_i:=r(\gr_i)$ and $\mu_i:=\mu(\gr_i)$. If $\alpha-1\leq\mu_i<\alpha$, 
\[
    h^0(\gr_i)\leq
    r_i\alpha\left(\mu_i-\frac{\alpha}{2}+\frac32\right).
\]
If $\alpha-2\leq\mu_i<\alpha-1$, 
\[
\begin{aligned}
    h^0(\gr_i)
    &\leq r_i(\alpha-1)
    \left(\mu_i-\frac{\alpha}{2}+2\right)\\
    &=r_i\alpha\left(\mu_i-\frac{\alpha}{2}+\frac32\right)
      -r_i(\mu_i-\alpha+2)\\
    &\leq r_i\alpha
    \left(\mu_i-\frac{\alpha}{2}+\frac32\right).
\end{aligned}
\]
Therefore,
\[
\begin{aligned}
    \beta-\delta
    &=h^0(E)=h^0(F)\\
    &\leq\sum_i h^0(\gr_i)\\
    &\leq\sum_i r_i\alpha
    \left(\mu_i-\frac{\alpha}{2}+\frac32\right)\\
    &=r\alpha\left(\mu'-\frac{\alpha}{2}+\frac32\right)\\
    &=\beta-\alpha c_1(T).
\end{aligned}
\]
It follows that
\[
    \alpha c_1(T)\leq\delta\leq2\alpha,
\]
so $c_1(T)\leq2$. Equivalently, the first Chern class of $F$
is bounded by $c_1(E)-2\leq c_1(F)\leq c_1(E)$.
Moreover, since $c_1\not\equiv0,1,2\pmod r$ by assumption,
$\alpha(F)=\alpha(E)=\alpha$. Since $r(F)=r$ and $h^0(F)=h^0(E)$, it follows that
\[
    \delta(F)=\beta(F)-h^0(F)=\delta-\alpha c_1(T).
\]

\begin{enumerate}[(i)]
    \item If $c_1(F)=c_1$, then $\mu(F)=\mu(E)$, and any $\mu$-destabilizing subsheaf of $F$ destabilizes $E$. Therefore, $F$ is a $\mu$-semistable torsion-free sheaf with deficiency $\delta$.
    \item If $c_1(F)=c_1-1$, then $\delta(F)=\delta-\alpha$.
    \item If $c_1(F)=c_1-2$, then $0\leq\delta(F)=\delta-2\alpha$. Since $\delta\leq2\alpha$, we have $\delta=2\alpha$ and $h^0(F)=\beta(F)$. Let $Q$ be the Harder-Narasimhan factors with slope exactly $\alpha-2$ (or $Q=0$ if there are no such terms), and write
\[
    0\to S\to F\to Q\to 0,
\]
where $\mu(Q)=\alpha-2$ and $r(Q)=m$. Since $F$ is
globally generated, $\alpha\geq2$ if $m\neq0$.
Moreover,
\[
    \alpha-2<\mu_{\min}(S)\leq\mu_{\max}(S)<\alpha,
\]
and $\mu(F)\leq\mu(S)<\alpha$, so $\alpha(S)=\alpha$.
By Proposition \ref{thebound},
\[
    \beta(F)=h^0(F)
    \leq h^0(S)+h^0(Q)
    \leq \beta(S)+m\binom{\alpha}{2}
    =\beta(F)
\]
so equality holds. By Proposition \ref{steinerlemma} and \cite[Corollary~5.6]{chr}, $S$ is a twisted
Steiner bundle with resolution
\[
    0\to\sh{O}(\alpha-2)^b
    \to\sh{O}(\alpha-1)^{b+r-m}
    \to S\to0,
\]
and $Q\cong\sh{O}(\alpha-2)^{\oplus m}$.
The resolution gives $H^1(S(2-\alpha))=0$, hence
\[
    \Ext^1(Q,S)
    \cong H^1(S(2-\alpha))^{\oplus m}=0.
\]
Therefore, $F\cong S\oplus\sh{O}(\alpha-2)^{\oplus m}$, where $m\geq0$.\qedhere
\end{enumerate}
\end{proof}

\begin{remark}
\label{ng}
    Suppose $r\geq2$ and $E$ is not generically globally generated.
    By \cite[Lemma~4.3]{chr},
    $\binom{\alpha+1}{2}\leq\delta\leq2\alpha$, so $\alpha\leq3$.
    Suppose to the contrary that $\mu(E)\geq1$, then $\alpha\in\{2,3\}$ and $h^0(E)>0$.
    Semistability gives $c_1(F)\leq r(F)\mu(E)$, hence
    \[
        (r-r(F))\mu(E)\leq c_1(E)-c_1(F).
    \]
    By Lemma \ref{priorsub}, the Harder-Narasimhan slopes of $F$ lie in
    $[\alpha-2,\alpha)$. Summing the section bounds from
    Proposition \ref{thebound} over its Harder-Narasimhan factors and using
    $\delta\leq2\alpha$, we obtain
    \[
        \alpha c_1(E)+\frac{r\alpha(3-\alpha)}2-2\alpha
        \leq h^0(E)=h^0(F)
        \leq\alpha c_1(F)+\frac{r(F)\alpha(3-\alpha)}2.
    \]
    Rearranging and dividing by $\alpha$ gives
    \[
        (r-r(F))\mu(E)\leq c_1(E)-c_1(F)
        \leq2+\frac{(r-r(F))(\alpha-3)}2.
    \]
    Combining these inequalities with $\mu(E)\geq\alpha-1$
    yields $(r-r(F))(\alpha+1)\leq4$, so $r(F)=r-1$.
    Integrality of $c_1(E)-c_1(F)$ then forces
    $\mu(F)=\mu(E)=\alpha-1$.

    Thus $F$ is $\mu$-semistable with
    \[
        \delta(F)=\delta-\binom{\alpha+1}{2}<\alpha,
    \]
    so $H^1(F)=0$ by Proposition \ref{gglemma}.
    Since $H^2(F)=H^2(E)=0$, we obtain
    \[
        \frac{\chi(F)}{r-1}
        =\frac{h^0(E)}{r-1}
        >\frac{h^0(E)}{r}
        \geq\frac{\chi(E)}r,
    \]
    contradicting Gieseker semistability. Hence sheaves that
    are not generically globally generated with deficiency at most $2\alpha$ can occur only
    when $0\leq\mu(E)<1$.
\end{remark}

\section{The potential components}
Based on the classification in Proposition \ref{classifi}, we will use the notation $B_{(i)}$, $B_{(ii)}$ and $B_{(iii)}$ to denote the sub-locus of type (i), type (ii) and type (iii) sheaves, respectively. We will also use $B_{ng}$ to denote the sub-locus of non-generically globally generated sheaves, when they exist. For $\chi\ll0$, we first rule out type (i), then study the remaining loci by writing $E$ as an extension of the evaluation cokernel by its image. 
\label{5}
\subsection{Sheaves of type (i)}
\begin{lemma}
    \label{boundfamlemma}
    Let $E$ be a globally generated torsion-free sheaf with rank $r$ and $c_1(E)=c_1$. \begin{itemize}
        \item If $c_1\leq3$, then $h^1(E)\leq h^0(E)-r$.
        \item If $c_1\geq 4$, then $h^1(E)\leq \frac{1}{2}(h^0(E)-r)(1-c_1)(2-c_1)$.
    \end{itemize}
\end{lemma}

\begin{proof}
    Since $E$ is globally generated, it is a quotient of $\sh{O}^h:=\sh{O}\otimes H^0(E)$. Let $K\subset \sh{O}^h$ be the kernel of the canonical evaluation map. Then the exact sequence \[0\to K\to \sh{O}^h\to E\to 0\] induces a long exact sequence \[0\to H^0(K)\to H^0(\sh{O}^h) \xrightarrow{\sim} H^0(E)\to H^1(K)\to H^1(\sh{O}^h)\to H^1(E)\to H^2(K)\to H^2(\sh{O}^h).\] Since $H^1(\sh{O}^h)=H^2(\sh{O}^h)=0$, we see that $H^0(K)=H^1(K)=0$ and $H^1(E)\cong H^2(K)$. Therefore, $h^1(E)=\chi(K)$. Suppose now that $\{\gr_1,\hdots ,\gr_k\}$ are the Harder-Narasimhan gradings of $K$, so that $\mu(\gr_k)=\mu_{\min}(K)$. Let $G\subset K$ be the kernel of $K\twoheadrightarrow \gr_k$, and let $F$ be the cokernel of $G\hookrightarrow K\hookrightarrow \sh{O}^h$. The snake lemma implies that there is an exact sequence \[0\to \gr_k\to F\to E\to 0.\] Since $F$ is a quotient of the semistable bundle $\sh{O}^h$, $\mu(F)\geq 0$, so $\mu_{\min}(K)=\mu(\gr_k)\geq -c_1$. Moreover, since $K$ is a subsheaf of $\sh{O}^h$, $\mu_{\max}(K)\leq 0$. 

    By Bogomolov's theorem (cf. \cite[Theorem~12.1.2]{LeP}), $\Delta_i:=\Delta(\gr_i)\geq0$. Therefore, \[\chi(K)=\sum_{i=1}^k\chi(\gr_i)=\sum_{i=1}^kr_i\left(\frac{1}{2}(\mu_i+1)(\mu_i+2)-\Delta_i\right)\leq\frac{1}{2}\sum_{i=1}^kr_i(\mu_i+1)(\mu_i+2).\] Since $-c_1\leq \mu_i\leq 0$ for all $i$, we see that 
    \begin{itemize}
        \item if $c_1\leq3$, $(\mu_i+1)(\mu_i+2)\leq 2$, so $\chi(K)\leq r(K)$;
        \item if $c_1\geq4$, $(\mu_i+1)(\mu_i+2)\leq (1-c_1)(2-c_1)$, so $\chi(K)\leq \frac{1}{2}r(K)(1-c_1)(2-c_1)$.
    \end{itemize}
    Since $r(K)=h-r=h^0(E)-r$, we have proven the claim.
\end{proof}

\begin{lemma}
    Let $E$ be a semistable sheaf with rank $r$, slope $\mu$, and deficiency $\delta\leq 2\alpha$. If $\chi(E)\ll0$, then $E$ cannot be a type (i) sheaf. 
\end{lemma}

\begin{proof}
    Recall that for a type (i) sheaf, the image of the canonical evaluation map $F\subset E$ has $r(F)=r(E)$ and $\mu(F)=\mu(E)$. The cokernel $T$ of $F\hookrightarrow E$ must be a torsion sheaf with $c_1(T)=0$, so $T$ is supported in dimension 0. In particular, $\chi(T)\geq 0$. On the other hand, Lemma \ref{boundfamlemma} shows that $\chi(F)$ is bounded below by a number that only depends on $h^0(E)$, $r$ and $\mu$. Since $\chi(E)=\chi(F)+\chi(T)$ is bounded below for a type (i) sheaf $E$, there will be a contradiction for $\chi(E)\ll0$. Thus, $E$ cannot be a type (i) sheaf. 
\end{proof}

We are mainly interested in an asymptotic description of the Brill-Noether locus, with $\chi\ll0$. Since in this case, type (i) sheaves make no contribution, there will be three loci $B_{(ii)}$, of type (ii) sheaves, $B_{(iii)}$, of type (iii) sheaves, and $B_{ng}$, of non-generically globally generated sheaves.

In all the loci listed above, the image of the canonical evaluation map $F$ is parametrized by an irreducible stack. If every cokernel $T$ of $F\hookrightarrow E$ also comes from an irreducible moduli stack $\sh{M}$, then the projective bundle $\sh{E}$ over $\sh{M}\times \sh{P}$ whose fibers are the projective spaces $\mathbb{P}\Ext^1(T,F)$ will be irreducible if the fiber dimension is constant over all pairs $(T,F)$. If a general extension in $\sh{E}$ is semistable, there is a rational map $\sh{E}\dashrightarrow M(r,\mu,\chi)$ given by the moduli property, and its image will also be irreducible.

First, we will show that in all three cases, the dimension of $\Ext^1(T,F)$ is constant over all pairs $(T,F)$. Note that in each case, $\chi(T,F)$ will be constant over all pairs $(T,F)$. In $B_{(ii)}$ and $B_{(iii)}$, the sheaf $T$ is a torsion sheaf, so $\Hom(T,F)=0$; in $B_{ng}$, $T
\cong I_Z(1)$ is a semistable sheaf with slope $1>\mu_{\max}(F)$, so $\Hom(T,F)=0$ as well. Hence, as long as $\dim\Ext^2(T,F)= \dim\Hom(F,T(-3))$ is constant, $\dim\Ext^1(T,F)$ will also be constant. To this end, we have the following lemma.

\begin{lemma}
    \label{extvanishing}
    Let $F$ be a globally generated torsion-free sheaf. Then for any sheaf $T$ with $h^0(T)=0$, $\Hom(F,T)=0$.
\end{lemma}

\begin{proof}
    Since $F$ is globally generated, the canonical evaluation map for $F$ is a surjection \[H^0(F)\otimes \sh{O}\twoheadrightarrow F.\] If there exists a nonzero map $F\to T$, then the composition $H^0(F)\otimes \sh{O}\twoheadrightarrow F\to T$ is also nonzero. In particular, there is a nonzero map $\sh{O}\to T$, so $H^0(T)\cong \Hom(\sh{O},T)\neq 0$, which contradicts the assumption. 
\end{proof}

Since $F$ is, by definition, the image of the canonical evaluation map, it is globally generated. Since in all the cases, $H^1(F)=0$, we must also have $H^0(T)=0$, which further implies that $H^0(T(-3))=0$. Thus, the lemma shows that $\Hom(F,T(-3))=0$, which implies that $\dim\Ext^1(T,F)$ is constant in all three cases.

\subsection{Sheaves of type (ii)}
For the remainder of the paper, we assume that $\gcd(r,c_1)=1$, so that the $\mu$-semistable extensions obtained in Section 3
are $\mu$-stable. Moreover, we restrict to numerical cases where $\ch(F)$ admits stable sheaves, so that a general $F$ is stable. The special structure of $F$ also allows alternative arguments that prove the stability of general extensions in additional numerical cases. We omit these arguments here, as they are not needed for the reducibility theorem in Section \ref{6}.

\begin{lemma}
    \label{typeiiFisgeneral}
    In case (ii), the sheaf $E$ is an extension of the form \[0\to F\to E\to \sh{O}_L(-d)\to 0,\] where $h^1(F)=0$, $d=1+h^1(E)$, and $L\subset\mathbb{P}^2$ is a line.
\end{lemma}

\begin{proof}
    Write $\mu(E)=\alpha-1+\frac{a}{r}$, where $1\leq a<r$
by the coprimality assumption. Let $Q$ be the
Harder-Narasimhan gradings of $F$ with slope less than $\alpha-1$, so that we have an exact sequence
\[
    0\to K\to F\to Q\to0.
\]
Since $K\subset E$, the semistability of $E$ gives
$c_1(K)\leq(r-r(Q))\mu(E)$. Therefore,
\[
\begin{aligned}
    c_1(Q)
    &=c_1(F)-c_1(K)\\
    &\geq r\mu(E)-1-(r-r(Q))\mu(E)\\
    &=r(Q)(\alpha-1)+\frac{r(Q)a}{r}-1\\
    &>r(Q)(\alpha-1)-1.
\end{aligned}
\]
By integrality, $c_1(Q)\geq r(Q)(\alpha-1)$, so
\[
    \alpha-1\leq\mu_{\min}(F)
    \leq\mu_{\max}(F)\leq\mu(E)<\alpha.
\]
Since $F$ is globally generated and
\[
    h^0(F)=\beta(F)-(\delta-\alpha)\geq\beta(F)-\alpha,
\] $F$ satisfies the hypotheses of Corollary \ref{ggcod1lemma},
and $h^1(F)=0$. Then, the cokernel of $F\hookrightarrow E$ must have no global sections. Since $T$ is a torsion sheaf with $c_1(T)=1$, $T$ must be a line bundle supported on a line $L$. Since it has no global sections, $T\cong \sh{O}_L(-d)$, and $h^1(F)=0$ implies that $d=1+h^1(E)$.
\end{proof}

In particular, the cokernel $T$ is parametrized by $\mathbb{P}H^0(\sh{O}(1))$, as $d$ is completely determined by $\chi(E)$. Let \[\sh{P}_0(\mathbf{v})\subset \sh{P}(\mathbf{v}):= \sh{P}(r,c_1-1,\chi=\beta-\delta)\] be the open substack of globally generated $F$ with $H^1(F)=0$ and $\alpha-2\leq \mu_{\min}(F)\leq \mu_{\max}(F)<\alpha$.

\begin{lemma}
    Suppose $r(\mathbf{v})\geq2$. For $\alpha\leq \delta\leq 2\alpha$, the stack $\sh{P}_0(\mathbf{v)}$ is nonempty and irreducible if 
    \begin{enumerate}
        \item $c_1-1\geq r$, or  
        \item $r>c_1-1>3$. 
    \end{enumerate}
\end{lemma}

\begin{proof}
     By \cite{HiL93}, the stack $\sh{P}$ of prioritary sheaves on $\mathbb{P}^2$ is irreducible, so if $\sh{P}_0\neq \varnothing$, it is also irreducible. For this character, it follows from the description in \cite[Example~1.14]{Hirz} that the generic Harder-Narasimhan filtration in $\sh{P}$ has $\alpha-2\leq \mu_{\min}\leq \mu_{\max}<\alpha$, so we only need to check the existence of globally generated sheaves. By \cite[Corollary~5.3]{CH20}, if $\chi(\mathbf{v})\geq r+2$ , then the general sheaf in $\sh{P}$ is globally generated, and the weak Brill-Noether theorem says that it has natural cohomologies. But by assumption, writing $\mu=\alpha-1+a/r$,
\[
\begin{aligned}
    \chi(\mathbf{v})&=\beta-\delta\\
    &\geq r\alpha\left(\mu-\frac{1}{2}\alpha+\frac{3}{2}\right)-2\alpha\\
    &\geq r\alpha\left(\frac{1}{2}\alpha+\frac{1}{2}+\frac{a}{r}\right)-2\alpha\\
    &=\frac{1}{2}r\alpha^2+\alpha\left(\frac{1}{2}r+a-2\right).\\    
\end{aligned}
\]
Due to the assumption $\gcd(r,c_1)=1$, we must have $a\geq1$. When $r\geq2$ and $\alpha\geq 2$, $\chi(\mathbf{v})\geq 2r\geq r+2$, so a general sheaf in $\sh{P}$ is globally generated. Therefore, $\sh{P}_0\neq \varnothing$.

If instead, $\alpha=1$, then we must have $\chi(\mathbf{v})\geq r+c_1-2$, so $\chi(\mathbf{v})\geq r+2$ for $c_1\geq4$.
\end{proof}

\begin{lemma}
    \label{torsionfree}
    Let $F\in \sh{P}_0$ be general and let $C\subset \mathbb{P}^2$ be an irreducible curve. For $d\gg0$, a general extension \[0\to F\to E\to\sh{O}_C(-d)\to 0\] is torsion-free. 
\end{lemma}

\begin{proof}
    Recall that we assume $r\geq2$, so a general prioritary sheaf $F$ is also locally free. Then, the proof proceeds exactly the same as in \cite[Lemma~6.5]{chr}.
\end{proof}

In the case that we are most interested in, Theorem \ref{stabilityofextension} yields the following result.

\begin{proposition}
    Suppose that $\mathbf{v}$ is not a strictly semi-exceptional character and $M(\mathbf{v})\neq \varnothing$. Let $F\in M(\mathbf{v})$ be a general sheaf with Chern character $\mathbf{v}$. For $d\gg0$, let $E$ be a general extension of the form \[0\to F\to E\to \sh{O}_L(-d)\to 0,\] where $L$ is a line in $\mathbb{P}^2$. Then, $E$ is semistable. 
\end{proposition}

Finally, we show that all the type (ii) sheaves with deficiency $\alpha\leq \delta\leq 2\alpha$ belong to the same irreducible component. We will use the notation $B^{\beta-\delta}_{(ii)}$ to denote the locus of type (ii) sheaves $E$ with $h^0(E)=\beta-\delta$.

\begin{proposition}
\label{nested}
    Let $\mu=\alpha-1+\frac{a}{r}$, where $1\leq a<r$. Suppose either $\alpha\geq2$, or $\alpha=1$ and $a\geq3$. For $\alpha<\delta\leq2\alpha$ and $\chi\ll0$, we have $B^{\beta-\delta+1}_{(ii)}      \subset \overline{B}^{\beta-\delta}_{(ii)}$.
\end{proposition}

\begin{proof}
    Let $E$ be a general sheaf in $B^{\beta-\delta+1}_{(ii)}$,
    given by the exact sequence
    \[
        0\to F\to E\to \sh{O}_L(-d)\to0.
    \]
    In this sequence, $F$ is a general sheaf in some
    prioritary stack, so we may assume that it is locally
    free. Let $p\in L$ be a general point where $E$ is locally free. There is a canonical isomorphism
    \[
        H^0(F|_L(d+1))\cong H^1(F^*|_L(-d-3))^*\cong\Ext^1(F,\sh{O}_L(-d-3))^*
        \cong \Ext^1(\sh{O}_L(-d),F),
    \]and let $\xi\in H^0(F|_L(d+1))$ be the preimage of the extension class of $E$. On the other hand, the restriction sequence induces \[
    \Hom(\sh{O}(-d),\sh{O}_p)\xrightarrow[]{l\cdot} \Hom(\sh{O}(-d-1),\sh{O}_p)\to \Ext^1(\sh{O}_L(-d),\sh{O}_p)\to \Ext^1(\sh{O}(-d),\sh{O}_p)=0,
    \] where $l$ is the defining function of $L$. Since $p\in L$, the map $l\cdot $ is identically zero, so we have an isomorphism \[H^0(\sh{O}_p)\cong \Hom(\sh{O}(-d-1),\sh{O}_p)\cong \Ext^1(\sh{O}_L(-d),\sh{O}_p).\]  
    
    We choose a section $\xi_0\in H^0(F|_L(d+1))$ in the following way:
    
    \begin{enumerate}
        \item When $\alpha\geq2$, observe that 
    \[
        \chi(F(-1))
        =\frac{r\alpha(\alpha-1)}{2}
          +(\alpha-1)a-\delta+2
        \geq r+a-2>0.
    \]
    The weak Brill-Noether theorem implies that
    $H^1(F(-1))=0$ and $H^0(F(-1))\neq0$. Choose $0\neq s\in H^0(F(-1))$. For general $L$ and $p\in L$, we have $s(p)\neq0$.
Choose $q\in H^0(\sh{O}_L(d+2))$ with $q(p)\neq0$, and set
$\xi_0=q\cdot s|_L$. Then $\xi_0(p)\neq0$. Since $F|_L(d+1)$ is globally generated, the evaluation map
$\textup{ev}_p:H^0(F|_L(d+1))\to F|_L(d+1)\otimes k(p)$ is surjective with rank at least 2, so
$\operatorname{ev}_p^{-1}(k\cdot\xi_0(p))$ is a proper
linear subspace. A general class $\xi$ lies
outside this subspace, and hence $\xi(p)$ and $\xi_0(p)$
are linearly independent.

\item When $\alpha=1$, by the same argument, we can choose a general $\xi_0\in H^0(F|_L(d+1))$ with $\xi_0(p)$ independent from $\xi(p)$. Here, we do not require the surjectivity of the evaluation map. 
    \end{enumerate} 
    
Let $V:=F|_L(d+1)\otimes \mathbb{C}(p)\cong F\otimes \mathbb{C}(p)$. Choose a general linear map $f:V\to \mathbb{C}$
satisfying $f(\xi(p))=0$, $f(\xi_0(p))=1$. Composing with evaluation at $p$ gives a surjection \[\hat{\lambda}:F|_L(d+1)\twoheadrightarrow\sh{O}_p,\] which induces a surjection $\lambda:F\twoheadrightarrow\sh{O}_p$. Via the identifications above, the assumption $f(\xi(p))=0$ implies that $\lambda_*(\xi)=0\in\Ext^1(\sh{O}_L(-d),\sh{O}_p)$.
Let $F'$ be the kernel of $\lambda$, the composition $F'\hookrightarrow F\hookrightarrow E$ gives us the commutative diagram
    \[
    \begin{tikzcd}
         & 0\arrow[swap]{d} & 0 \arrow[swap]{d} &  & \\%
         & F' \ar[equal]{r} \arrow[swap]{d} & F'  \arrow[swap]{d} & &  \\%
        0\arrow{r}  & F \arrow{r} \arrow[swap]{d} & E \arrow{r} \arrow[swap]{d} & \sh{O}_L(-d)  \arrow{r}  \ar[equal]{d}& 0 \\%
        0\arrow{r} & \sh{O}_p \arrow{r}\arrow[swap]{d} & \sh{O}_p\oplus \sh{O}_L(-d) \arrow{r}\arrow[swap]{d}  &  \sh{O}_L(-d) \arrow{r}  & 0 \\
        &0 & 0 &  & \\
    \end{tikzcd}
    \]

We claim that $F'$ is globally generated. When $\alpha\geq2$, by our choice of $\xi_0$ and $\lambda$, the map
    $H^0(F(-1))\to H^0(\sh{O}_p)$ induced by $\lambda$ is surjective, so the exact sequence \[H^0(F(-1))\twoheadrightarrow H^0(\sh{O}_p)\to H^1(F'(-1))\to H^1(F(-1))=0\] implies that $H^1(F'(-1))=0$. Since $F$ is globally generated,
    \[
        H^2(F'(-2))\cong H^2(F(-2))\cong \Hom(F,\sh{O}(-1))^*=0.
    \]
    Thus, $F'$ is $0$-regular, and hence globally generated (see \cite[Lemma~33.35.12]{Stacks}).

When $\alpha=1$, we must have $\delta=2$, and $F$ is a
general Steiner bundle. An elementary modification at $p$
yields a resolution
\[
    0\to\sh{O}(-1)^{a-1}
    \to\sh{O}^{r+a-2}\oplus I_p\to F'\to0.
\]
Consider the locus of quotients $[f]$ in
$\mathbb{P}\Hom(F,\sh{O}_p)$ for which the component
$\sh{O}(-1)^{a-1}\to I_p$ in the induced resolution of
$\ker f$ is not surjective. For a general Steiner matrix,
determinantal calculations show that this locus has
codimension $a-2\geq2$ when $a\geq4$, and is an irreducible
quadric hypersurface when $a=3$
(see \cite[Proposition~1.1]{BV}). In either case, it contains
no hyperplane. Therefore, for a general choice of $\lambda$
in the hyperplane defined by $f(\xi(p))=0$, the map $\sh{O}(-1)^{a-1}\to I_p$ is surjective.
Canceling $I_p$ from the resolution gives a surjection
$\sh{O}^{r+a-2}\twoheadrightarrow F'$, proving that
$F'$ is globally generated.
    
    Let $T:=\sh{O}_p\oplus\sh{O}_L(-d)$, then the functor
    $\Hom(E,-)$, applied on the middle column, induces
    the exact sequence
    \[
        \Ext^1(E,E)\to\Ext^1(E,T)\to\Ext^2(E,F')
        \cong\Hom(F',E(-3))^*.
    \]
    Applying $\Hom(-,E(-3))$ on the left column, we have
    \[
        \Hom(F,E(-3))\to\Hom(F',E(-3))
        \to\Ext^1(\sh{O}_p,E(-3))
        \cong\Ext^1(E,\sh{O}_p)^*.
    \]
    Recall that $F$ is a prioritary sheaf with
    $\alpha(F)-2\leq\mu_{\min}(F)\leq\mu_{\max}(F)<\alpha$,
    and that $E(-3)$ is semistable with
    $\mu(E(-3))<\alpha(E)-3$.
    By assumption, $\alpha(F)=\alpha(E)$, so the slope
    inequalities imply that $\Hom(F,E(-3))=0$.
    On the other hand, since $E$ is locally free at $p$,
    \[
        \Ext^1(E,\sh{O}_p)
        \cong H^1(E^*\otimes\sh{O}_p)=0.
    \]
    Therefore, $\Ext^2(E,F')=0$, so the map $e:\Ext^1(E,E)\to\Ext^1(E,T)$
    is surjective.

   Consider the stack morphism from the stack of filtered sheaves to the stack of coherent sheaves, defined by 
\[
    \pi:\textup{Filt}(\ch(F'),\ch(E))
    \to\textup{Coh}(\ch(T)),
    \quad
    [0\to A\to B\to C\to0]\mapsto[C].
\]
Since $E$ is semistable, deformations of $E$ are unobstructed.
The surjectivity of $e$ implies that $\pi$ is smooth at $[F',E]$ (see
\cite[Lemmas~91.11.6--91.11.8 and
Lemma~106.8.7]{Stacks}). Let $B$ be the base of the deformation $\mathcal{T}$
of $T$ with generic fiber $\sh{O}_L(1-d)$.
Pulling back $\pi$ along the moduli map
$B\to\textup{Coh}(\ch(T))$ defined by $\mathcal{T}$, we obtain a map \[p:\textup{Filt}(\ch(F'),\ch(E))\times_{\textup{Coh(\ch(T))}}B\to B,\] which is smooth at the point corresponding to the original sequence. An \'etale-local section of $p$ gives us a family 
\[
    0\to\mathcal{F}'\to\mathcal{E}\to\mathcal{T}\to0
\]
specializing to the original sequence, after an
\'etale base change at $0$.

    Up to shrinking the base, the fiber
    $\mathcal{E}_t$ is semistable, and the fiber
    $\mathcal{F}'_t$ has $H^1(\mathcal{F}'_t)=H^2(\mathcal{F}'_t)=0$. Since $F'$ is globally generated and $H^1(F')=0$, the fiber $\mathcal{F}'_t$ remains globally generated after shrinking the base. Since $d\gg0$, the generic quotient
    $\sh{O}_L(1-d)$ has no global sections. Therefore,
    \[
        h^0(\mathcal{E}_t)
        =h^0(\mathcal{F}'_t)=\beta-\delta,
    \]
    and $\mathcal{F}'_t$ is the image of the canonical
    evaluation map. Thus, the generic fiber belongs to
    $B^{\beta-\delta}_{(ii)}$.
    Since $E$ is general in the irreducible locus
    $B^{\beta-\delta+1}_{(ii)}$, we conclude that $B^{\beta-\delta+1}_{(ii)}
        \subset\overline{B}^{\beta-\delta}_{(ii)}$.
\end{proof}

Since for $\alpha\leq\delta<2\alpha$ and $\chi\ll0$, all semistable sheaves with deficiency $\delta$ are type (ii) sheaves, we immediately obtain the following result, which extends \cite[Corollary~6.2]{chr}. 

\begin{corollary}
\label{extendingchr}
    Let $\mu=\alpha-1+\frac{a}{r}$, where $1\leq a<r$. Suppose either $\alpha\geq2$, or $\alpha=1$ and $a\geq3$. When $\alpha\leq\delta<2\alpha$ and $\chi\ll0$, the Brill-Noether locus $B^{\beta-\delta}$ is irreducible if it is nonempty. 
\end{corollary}

\subsection{Sheaves of type (iii)}

\begin{lemma}
    \label{typeiiiFisgeneral}
    In case (iii), the sheaf $E$ is an extension of the form \[0\to F\to E\to T\to 0,\] where $F\cong S\oplus \sh{O}(\alpha-2)^m$, and $T$ is a pure dimension 1 torsion sheaf of degree two. When the support is an irreducible conic $C$, $T\cong \sh{O}_C(-D)$, where $D$ is a divisor on $C$ with $\deg D=1+h^1(E)$.
\end{lemma}

\begin{proof}
    For all $m\geq 0$, we have $h^1(F)=0$. Therefore, $T$ must have no global section, so it must be pure of dimension 1. Since $c_1(T)=2$, it is supported on a degree 2 curve. When $C$ is irreducible, it is isomorphic to $\mathbb{P}^1$. Therefore, $T\cong \sh{O}_C(-D)$ for some divisor $D$ on $C$. Since $h^1(F)=h^2(F)=0$, we then have \[H^1(E)=H^1(\sh{O}_C(-D))\cong H^0(\sh{O}_C(D-2p))^*,\] where $p$ denotes the class of a point on $C$. Since $h^0(\sh{O}_C(D-2p))=\deg D-1$, the degree of $D$ is then $\deg D=1+h^1(E)$.
\end{proof}

\begin{proposition} 
    \label{typeiigeneral}
    Let $F$ be a general twisted Steiner bundle. Let $C\subset \mathbb{P}^2$ be an irreducible conic, and suppose that $E$ is a general extension \[0\to F\to E\to \sh{O}_C(-D)\to 0,\] where $D$ is a degree $d$ divisor on $C$ with $d\gg0$. If $\mu(F)-\lfloor\mu(F)\rfloor> \varphi-1$, then $E$ is semistable.
\end{proposition}

\begin{proof}
    By Lemma \ref{torsionfree}, since $F\in \sh{P}_0$, for irreducible $C$, a general extension $E$ will be torsion-free. Then, the claim is immediate from Theorem \ref{stabilityofextension}, since when $\mu(F)-\lfloor\mu(F)\rfloor=\frac{a-2}{r}> \varphi-1$, a general twisted Steiner bundle $F$ is $\mu$-stable. 
\end{proof}
Note that the sheaves $S\oplus \sh{O}(\alpha-2)^m$ live inside the same irreducible prioritary stack, and the generic choice is the twisted Steiner bundle we get when $m=0$, so Proposition \ref{typeiigeneral} is enough. Also note that we have only shown the semistability of the extension assuming that $T$, the cokernel of $F\hookrightarrow E$, is supported on an irreducible conic. When $T$ is supported on two distinct lines or a double line, it does not seem immediate that a general extension $E$ will still be torsion-free or semistable. However, for our purposes, it suffices to show that all the choices of $T$ belong to the same irreducible stack, which then implies that the locus of type (iii) sheaves is irreducible. 
\begin{lemma}
\label{conicquotientirreducibility}
    Let $\mathfrak{T}_{\chi}$ be the stack of pure one-dimensional sheaves $T$ on $\mathbb{P}^2$
    with \[c_1(T)=2,\quad \chi(T)=\chi\leq 0,\quad\textup{and}\quad  h^0(T)=0.\]
    Then $\mathfrak{T}_{\chi}$ is irreducible,
    and the locus of sheaves supported on smooth conics is dense.
\end{lemma}

\begin{proof}
    For any subsheaf $T'\subset T$ with
    $T\in\mathfrak{T}_{\chi}$, we have $h^0(T')=0$, so
    \[
        \chi(T')=-h^1(T')\leq 0.
    \]
    By upper semi-continuity, $\mathfrak{T}_{\chi}$ is an open substack of
    $\mathcal{M}_{\bullet}^{0}(2H,\chi)$ introduced in
    \cite[Definition~2.4]{Yuan18}. Let
    $\mathfrak{T}_{\chi}^{s}\subset\mathfrak{T}_{\chi}$
    be the locus of stable sheaves. \cite[Proposition~2.7]{Yuan18} implies that $\dim\bigl(\mathfrak{T}_{\chi}\setminus\mathfrak{T}_{\chi}^{s}\bigr)\leq 3.$
    On the other hand, every irreducible component of
    $\mathfrak{T}_{\chi}$ has dimension at least
    \[
        \dim\Ext^1(T,T)-\dim\Ext^2(T,T)-\dim\Hom(T,T)
        =-\chi(T,T)=4.
    \] Since the non-stable locus has dimension less than 4, the stable locus $\mathfrak{T}_{\chi}^{s}$ must be dense in $\mathfrak{T}_{\chi}$. By \cite[Theorem~4.5]{Yuan18}, the coarse moduli space of semistable sheaves with these invariants is irreducible, so the open substack $\mathfrak{T}_{\chi}^s$ is irreducible. Since it is dense in $\mathfrak{T}_{\chi}$, $\mathfrak{T}_{\chi}$ is also irreducible. Since the locus of sheaves supported on smooth
    conics is nonempty and open, it is dense in
    $\mathfrak{T}_{\chi}$. 
\end{proof}

\subsection{Sheaves that are not generically globally generated}

In Remark \ref{ng}, we saw that a non-generically globally generated sheaf $E$ with deficiency at most $2\alpha$ may arise only when the slope $0\leq \mu(E)<1$. Therefore, we will only consider sheaves with slopes in this range. 

\begin{lemma}
    Suppose $E\in M(r,c_1,\chi)$ is semistable, not generically globally generated, with $1\leq c_1\leq r$ and $h^0(E)=r+c_1-2$. Let $F$ be the image of the canonical evaluation map in $E$. Then $F$ is a Steiner bundle given by \[0\to \sh{O}(-1)^{c_1-1}\to\sh
    O^{r+c_1-2}\to F\to0,\] and $E$ is an extension \[0\to F\to E\to I_Z(1)\to 0\] for some codimension two subscheme $Z\subset \mathbb{P}^2$ with length $|Z|=3+h^1(E)$.
\end{lemma}

\begin{proof}

Since $\alpha(F)=1$, by Lemma \ref{priorsub}, the subsheaf $F$ must be prioritary, with $-1\leq \mu_{\min}(F)\leq \mu_{\max}(F)<1$. Moreover, since $F$ is a quotient of $\sh{O}^{r+c_1-2}$, the inequality above can be refined to $0\leq \mu_{\min}(F)\leq \mu_{\max}(F)<1$. By Proposition \ref{thebound}, $h^0(F)\leq\beta(F)$. Since $r(F)\leq r-1$ and $c_1(F)\leq c_1-1$, \[r+c_1-2=h^0(F)\leq \beta(F)= r(F)+c_1(F)\leq r+c_1-2,\] so equality must hold. By Proposition \ref{steinerlemma}, $F$ must be a Steiner bundle of the given form. Moreover, the cokernel $Q$ is a rank 1 sheaf with $c_1(Q)=1$. Consider the torsion sequence of $Q$, given by \[0\to T\to Q\to I_Z(1-t)\to 0,\] where $t:=c_1(T)$ is a nonnegative integer. Since $F$ is a vector bundle and $E$ is torsion-free, $Q$ cannot have torsion supported in codimension 2, so $T$ is either 0 or supported in codimension 1. Since $E\to Q\to I_Z(1-t)$ is surjective and $E$ is semistable, we must have $\mu(E)\leq \mu(I_Z(1-t))=1-t$. Since $0<\mu(E)<1$ and $t\geq0$, the only possibility is $t=0$. Thus, we see that $T\cong 0$ and $Q\cong I_Z(1)$.

From the exact sequence \[0\to F\to E\to I_Z(1)\to 0,\] we see that $\chi(I_Z(1))=\chi(E)-\chi(F)$. Since $\chi(E)=h^0(E)-h^1(E)$ and $\chi(F)=h^0(E)$, we must have $\chi(I_Z(1))=-h^1(E)$. The exact sequence \[0\to I_Z(1)\to \sh{O}(1)\to \sh{O}_Z\to 0\] then implies that \[3-|Z|=\chi(I_Z(1))=-h^1(E),\] or $|Z|=3+h^1(E)$.
\end{proof}

\begin{remark}
    Note that if $c_1(E)=0$ and $r\geq3$, then the semistability of $\sh{O}$ and $E$ implies that \[0=\mu(\sh{O})\leq \mu(F)\leq \mu(E)=0,\] so $\mu(F)=0$. Moreover, \[1=\frac{1}{r-2}\chi\left(\sh{O}^{r-2}\right)\leq \frac{1}{r(F)}\chi(F)\leq\frac{1}{r}\chi(E). \] By the Riemann-Roch theorem, \[r\leq \chi(E)=r\left(\frac{1}{2}(\mu+1)(\mu+2)-\Delta\right)=r-r\Delta,\] which implies that $\Delta\leq 0$. Since $E$ is semistable, we must have $\Delta=0$ and $E\cong \sh{O}^r$, as $\sh{O}$ is an exceptional bundle. In this case, $E$ must be globally generated. On the other hand, when $r=2$, $H^0(E)=0$, so the Brill-Noether locus $B^0$ is the whole stable locus $M^s(2,0,\chi)$. This is why we make the assumption that $c_1\geq1$.
\end{remark}

\begin{proposition}
    Let $F$ be a general Steiner bundle, and let $Z$ be a general collection of points in $\mathbb{P}^2$ such that $h^0(I_Z(1))=0$ and $|Z|\gg0$. Let $E$ be a general extension \[0\to F\to E\to I_Z(1)\to 0.\]  If $\varphi-1<\mu(F)<1$, then $E$ is semistable.
\end{proposition}

\begin{proof}
    This follows from Corollary \ref{notorsionextension}, since $F$ is a general stable bundle, $\chi(I_Z(1))=3-|Z|\ll0$, and Property \ref{propq} reduces to $\mu(I_Z(1))=1>\mu(F)$.
\end{proof}

\section{Dimension and reducibility}
\label{6}

In this section, we will consider the Brill-Noether locus with deficiency at most $2\alpha$ in the moduli space $M(r,\mu,\chi)$, where $r\geq 2$, $\gcd(r,c_1)=1$, $\chi\ll0$, $\mu=\alpha-1+\frac{a}{r}$ and $\varphi-1<\frac{a-2}{r}<\frac{a}{r}<1$. Throughout this section, we will also use $h^1:=h^1(E)$ for a sheaf $E$ belonging to the Brill-Noether locus in discussion. This choice of the range of slopes has three advantages: 
\begin{itemize}
    \item Together with the coprimality assumption, this range of slopes allows both a sheaf $E\in M(r,\mu,\chi)$ and the image of the canonical evaluation map $F\subset E$ to be stable, so that we can explicitly compute the dimension. 
    \item Since $F$ can be stable and $\sh{P}_0\neq \varnothing$, type (ii) sheaves exist.
    \item We have $\alpha(F)=\alpha(E)$.  
\end{itemize}

We first present a lemma that is an easy consequence of the Riemann-Roch theorem. It helps with our computations in the rest of this section. 

\begin{lemma}
    Let $F$ be a torsion-free sheaf with rank $r$, slope $\mu=\alpha-1+\frac{a}{r}$, deficiency $\delta$, and $h^1(F)=h^2(F)=0$. Then, the discriminant of $F$ is \[\Delta(F)=\frac{a(a+r)}{2r^2}+\frac{\delta}{r}.\]
\end{lemma}

\begin{proof}
    Since $h^1(F)=h^2(F)=0$, we have $\chi(F)=h^0(F)=\beta(F)-\delta$.
    Riemann-Roch and $\mu=\alpha-1+a/r$ give
    \[
        \Delta(F)
        =\frac{(\mu+1)(\mu+2)}{2}
         -\alpha\left(\mu-\frac{\alpha}{2}+\frac{3}{2}\right)
         +\frac{\delta}{r}
        =\frac{a(a+r)}{2r^2}+\frac{\delta}{r}.\qedhere
    \]
\end{proof}

Recall that by Lemma \ref{extvanishing}, the dimension of the extension space between $T$ and $F$ will be constant over all choices of $T$ and $F$ in their moduli stacks, so we may compute the dimension of the corresponding locus using a general choice of $T$ and $F$.

\begin{proposition}
    For each $\alpha\leq \delta\leq 2\alpha$, the dimension of the locus of type (ii) sheaves with deficiency $\delta$ is \[\dim B^{\beta-\delta}_{(ii)}=a^2+(r-1)a-r^2+(\delta+\beta-\alpha-\chi+1)r+2.\] In particular, when $0\leq \mu<1$, \[\dim B^{\beta-\delta}_{(ii)}=c_1^2+(r-1)c_1-r^2+(\delta+r+c_1-\chi)r+2.\]
\end{proposition}

\begin{proof}
    For type (ii) sheaves, the subsheaf $F$ has rank $r$, $c_1(F)=c_1(E)-1$, and $h^1(F)=0$. Note that the moduli space $M(\ch(F))$ is always nonempty since $\chi(F)\leq \chi(S)$, where $S$ is a $\mu$-stable twisted Steiner bundle with the same rank and slope as $F$, and a general $F$ is stable. Since \[\Delta(F)=\frac{(a-1)(a+r-1)}{2r^2}+\frac{\delta(F)}{r}=\frac{(a-1)(a+r-1)}{2r^2}+\frac{\delta-\alpha}{r},\] the dimension of $M(\ch(F))$ is \[
    \begin{aligned}
        \dim M(\ch(F))&=1-\chi(F,F)\\
        &=1-r^2\left(1-2\Delta(F)\right)\\
        &=(a-1)(a+r-1)+2(\delta-\alpha) r -r^2+1\\
        &=a^2+(r-2)a-r^2+(2\delta-2\alpha-1)r+2.
    \end{aligned}
    \]
   
    Applying the functor $\Hom(-,F)$ to the exact sequence $0\to \sh{O}(-d-1)\to\sh{O}(-d)\to\sh{O}_L(-d)\to 0$, we have the exact sequence 
    \[\Hom(\sh{O}_L(-d),F)\to H^0(F(d))\to H^0(F(d+1))\to \Ext^1(\sh{O}_L(-d),F)\to H^1(F(d)).\]
    Since $\sh{O}_L(-d)$ is torsion and $F$ is torsion-free, $\Hom(\sh{O}_L(-d),F)=0$. Moreover, since $H^1(F)=0$ and $d\geq0$, $H^1(F(d))=0$. Therefore, 
    \[
    \begin{aligned}
        \dim\mathbb{P}\Ext^1(\sh{O}_L(-d),F)&=\ext^1(\sh{O}_L(-d),F)-1\\
        &=h^0(F(d+1))-h^0(F(d))-1\\
        &=\chi(F(d+1))-\chi(F(d))-1\\
        &=r(d+\alpha-1+\frac{a-1}{r}+2)-1\\
        &=a+r(\alpha+d+1)-2.\\
    \end{aligned}
    \]
    
    Then, 
    \[
    \begin{aligned}
        \dim B^{\beta-\delta}_{(ii)}&=\dim M(\ch(F))+\dim\mathbb{P}\Ext^1(\sh{O}_L(-d),F)+\dim \mathbb{P}^{2*}\\
        &=\left(a^2+(r-2)a-r^2+(2\delta-2\alpha-1)r+2\right)+\left(a+r(\alpha+d+1)-2\right)+2\\
        &=a^2+(r-1)a-r^2+(2\delta-\alpha+d)r+2.\\
    \end{aligned}
    \]
    Here, \[d=h^1(E)+1=h^0(E)-\chi+1=\beta-\delta-\chi+1,\] so 
    \[\dim B^{\beta-\delta}_{(ii)}=a^2+(r-1)a-r^2+(\delta+\beta-\alpha-\chi+1)r+2.\qedhere\]
\end{proof}

\begin{proposition}
    The dimension of the locus of type (iii) sheaves corresponding to smooth conics is \[\dim B_{(iii)}=a^2+(r-2)a-r^2+(2\alpha+h^1+2)r+5.\] In particular, when $0\leq \mu<1$, \[\dim B_{(iii)}=c_1^2+(r-2)c_1-r^2+(4+h^1)r+5.\]
\end{proposition} 

\begin{proof}
    In this proof, $\sh{O}_C(t)$ denotes the degree-$t$ line
bundle on $C\cong\mathbb{P}^1$. By the discussion before Lemma \ref{conicquotientirreducibility}, for a general $E\in B_{(iii)}$, the quotient is supported on a smooth conic, and the image of the canonical evaluation map is a $\mu$-stable twisted Steiner bundle $S:=F$ with \[\Delta(S)=\frac{(a-2)(a+r-2)}{2r^2}+\frac{\delta(S)}{r}=\frac{(a-2)(a+r-2)}{2r^2},\] and the cokernel of $S\hookrightarrow E$ is of the form $\sh{O}_C(-b)$, where $C$ is an irreducible conic in $\mathbb{P}^2$. The dimension of the moduli space $M(\ch(S))$ is then 
    \[
    \begin{aligned}
        \dim M(\ch(S))&=1-\chi(S,S)\\
        &=1-r^2(1-2\Delta)\\
        &=(a-2)(a+r-2)-r^2+1\\
        &=a^2+(r-4)a-r^2-2r+5.\\
    \end{aligned}
    \]
    Applying the functor $\Hom(\sh{O}_C(-b),-)$ to sequence \[0\to \sh{O}(\alpha-2)^{a-2}\to\sh{O}(\alpha-1)^{r+a-2}\to S\to 0,\] we have the long exact sequence \[
    \begin{aligned}
        \Hom(\sh{O}_C(-b),S)&\to \Ext^1(\sh{O}_C(-b),\sh{O}(\alpha-2))^{a-2}\to\Ext^1(\sh{O}_C(-b),\sh{O}(\alpha-1))^{r+a-2}\\
        &\to \Ext^1(\sh{O}_C(-b),S)\to \Ext^2(\sh{O}_C(-b),\sh{O}(\alpha-2))^{a-2}\\
    \end{aligned}
    \]
    Since $\sh{O}_C(-b)$ is torsion and $S$ is torsion-free, $\Hom(\sh{O}_C(-b),S)=0$. Moreover, 
    \[\Ext^2(\sh{O}_C(-b),\sh{O}(\alpha-2))=\Hom(\sh{O},\sh{O}_C(-2\alpha-b-2))^*=H^0(\sh{O}_C(-2\alpha-b-2))^*=0.\]
    Therefore, 
    \[
    \begin{aligned}
        &\phantom{=}\dim\mathbb{P}\Ext^1(\sh{O}_C(-b),S)\\
        &=\ext^1(\sh{O}_C(-b),S)-1\\
        &=(r+a-2)\ext^1(\sh{O}_C(-b),\sh{O}(\alpha-1))-(a-2)\ext^1(\sh{O}_C(-b),\sh{O}(\alpha-2))-1\\
        &=(r+a-2)h^1(\sh{O}_C(-2\alpha-b-4))-(a-2)h^1(\sh{O}_C(-2\alpha-b-2))-1\\
        &=(r+a-2)h^0(\sh{O}_{\mathbb{P}^1}(2\alpha+b+2))-(a-2)h^0(\sh{O}_{\mathbb{P}^1}(2\alpha+b))-1\\
        &=(r+a-2)(2\alpha+b+3)-(a-2)(2\alpha+b+1)-1\\
        &=2a+(2\alpha+b+3)r-5.\\
    \end{aligned}
    \]
    The dimension of the locus of type (iii) sheaves is thus 
    \[
    \begin{aligned}
        \dim B_{(iii)}&=\dim M(\ch (S))+\dim\mathbb{P}\Ext^1(\sh{O}_C(-b),S)+\dim\mathbb{P}H^0(\sh{O}(2))\\
        &=\left(a^2+(r-4)a-r^2-2r+5\right)+\left(2a+(2\alpha+b+3)r-5\right)+5\\
        &=a^2+(r-2)a-r^2+(2\alpha+b+1)r+5.\\
    \end{aligned}
    \]
    Here, $b=h^1(E)+1$.
\end{proof}

\begin{proposition}
    When $0\leq \mu<1$, the dimension of the locus of sheaves that are not generically globally generated is \[\dim B_{ng}=c_1^2+(r-3)c_1-r^2+(4+h^1)r+(4+h^1).\]
\end{proposition}

\begin{proof}
    For a general $E\in B_{ng}$, the image of the evaluation map is a $\mu$-stable Steiner bundle $S$ with $r(S)=r-1$ and $c_1(S)=c_1-1$. Since \[\Delta(S)=\frac{(c_1-1)(c_1+r-2)}{2(r-1)^2}+\frac{\delta(S)}{r-1}=\frac{(c_1-1)(c_1+r-2)}{2(r-1)^2},\] the dimension of the moduli space $M(\ch(S))$ is \[
    \begin{aligned}
        \dim M(\ch(S))&=1-\chi(S,S)\\
        &=1-(r-1)^2(1-2\Delta(S))\\
        &=(c_1-1)(c_1+r-2)-r^2+2r\\
        &=c_1^2+(r-3)c_1-r^2+r+2.\\
    \end{aligned}
    \]

    Applying the functor $\Hom(I_Z(1),-)$ to sequence $0\to \sh{O}(-1)^{c_1-1}\to\sh{O}^{r+c_1-2}\to S\to 0$, we have the long exact sequence 
    \[
    \begin{aligned}
        \Hom(I_Z(1),S)&\to \Ext^1(I_Z(1),\sh{O}(-1))^{c_1-1}\to\Ext^1(I_Z(1),\sh{O})^{r+c_1-2}\\
        &\to \Ext^1(I_Z(1),S)\to \Ext^2(I_Z(1),\sh{O}(-1))^{c_1-1}\\
    \end{aligned}
    \]
    Since both $I_Z(1)$ and $S$ are stable and $\mu(I_Z(1))>\mu(S)$, $\Hom(I_Z(1),S)=0$. Moreover, \[\Ext^2(I_Z(1),\sh{O}(-1))\cong \Hom(\sh{O},I_Z(-1))^*=H^0(I_Z(-1))^*=0.\]Therefore, 
    \[
    \begin{aligned}
        \dim\mathbb{P}\Ext^1(I_Z(1),S)&=\ext^1(I_Z(1),S)-1\\
        &=(r+c_1-2)\ext^1(I_Z(1),\sh{O})-(c_1-1)\ext^1(I_Z(1),\sh{O}(-1))-1\\
        &=(r+c_1-2)h^1(I_Z(-2))-(c_1-1)h^1(I_Z(-1))-1.\\
    \end{aligned}
    \]
    The exact sequence $0\to I_Z(-i)\to \sh{O}(-i)\to \sh{O}_Z\to 0$ induces the exact sequence \[0=H^0(\sh{O}(-i))\to H^0(\sh{O}_Z)\to H^1(I_Z(-i))\to H^1(\sh{O}(-i))=0,\] so $h^1(I_Z(-i))=h^0(\sh{O}_Z)=|Z|$. Therefore, \[\dim\mathbb{P}\Ext^1(I_Z(1),S)=(r-1)|Z|-1.\] Note that for a general collection of points, $|Z|=h^0(\sh{O}(1))+h^1(I_Z(1))=3+h^1(E)=3+h^1$, so 
    \[
    \begin{aligned}
        \dim B_{ng}&=\dim M(\ch (S))+\dim\mathbb{P}\Ext^1(I_Z(1),S)+2|Z|\\
        &=\left(c_1^2 + (r-3)c_1 - r^2+r+2\right)+\left((r-1)(3+h^1)-1\right)+2(3+h^1)\\
        &=c_1^2+(r-3)c_1-r^2+(4+h^1)r+(4+h^1).\\
    \end{aligned}
    \]\end{proof}

\begin{theorem}
\label{main}
    Suppose that $r\geq2$, $c_1>0$, $\gcd(r,c_1)=1$ and $\chi\ll0$. Let $a\in\mathbb{N}$ be such that $\mu=\frac{c_1}{r}=\alpha-1+\frac{a}{r}$, and suppose $\varphi-1<\frac{a-2}{r}<\frac{a}{r}<1$. Let $B^{\beta-2\alpha}\subset M(r,\mu,\chi)$ be the
    Brill-Noether locus with deficiency at most $2\alpha$. Then 
    \begin{enumerate}
        \item if $\alpha\geq2$, $B^{\beta-2\alpha}$ has two components $\overline{B}^{\beta-2\alpha}_{(ii)}$ and $\overline{B}_{(iii)}$;
        \item if $\alpha=1$, $B^{\beta-2\alpha}$ has three components $\overline{B}^{\beta-2}_{(ii)}$, $\overline{B}_{(iii)}$, and $\overline{B}_{ng}$.
    \end{enumerate}
\end{theorem}

\begin{proof}
    Since $\alpha\geq1$ and $a\geq4$, the dimension formulas give
    \[
        \dim B^{\beta-2\alpha}_{(ii)}-\dim B_{(iii)}
        =a+(\alpha-1)r-3>0.
    \]

    When $\alpha=1$ and $\chi\ll0$, we also have $h^1\gg0$, so
    \[
        \dim B_{ng}-\dim B^{\beta-2}_{(ii)}=h^1-2c_1+2>0.
    \]

    For all $\delta<2\alpha$, we have seen that $B^{\beta-\delta}_{(ii)}\subset \overline{B}^{\beta-2\alpha}_{(ii)}$ in Proposition \ref{nested}. Suppose that a general sheaf $E\in B_{(iii)}$ is contained in $\overline{B}^{\beta-2\alpha}_{(ii)}$. Since $E$ is a type (iii) sheaf, the image of the canonical evaluation map $F\subset E$ has rank $r$ and first Chern class $c_1-2$. On the other hand, there exists a one-parameter family of type $(ii)$ sheaves that specializes to $E$. By properness of the relative Quot scheme with fixed Hilbert polynomial (see \cite[Lemma~108.6.2]{Stacks}), the generic quotient extends over the base. Its kernel on the special fiber is a subsheaf $S\subset E$ with $r(S)=r$ and $c_1(S)=c_1-1$.
    The generic kernels are the images of the evaluation maps and have $h^0(E)$ sections, so upper
    semi-continuity implies that $h^0(S)\geq h^0(E)$, and consequently $H^0(S)\cong H^0(E)$. Therefore, the evaluation map of $E$ factors through $S$, so we must have $F\subset S$. The quotient $S/F$ is a torsion  sheaf with $c_1(S/F)=c_1(S)-c_1(F)=1$. However, the injective map $S\hookrightarrow E$ induces an injective map \[S/F\hookrightarrow E/F\cong \sh{O}_C(-D),\] where $C$ is an irreducible conic, which is a contradiction. Thus, a general $E\in B_{(iii)}$ lies
    outside the irreducible component $\overline{B}^{\beta-2\alpha}_{(ii)}$. When $\alpha\geq2$, every sheaf in the Brill-Noether locus is of either type (ii) or type (iii), so $B^{\beta-2\alpha}$ is reducible with two components $\overline{B}^{\beta-2\alpha}_{(ii)}$ and $\overline{B}_{(iii)}$.

    Now, let $\alpha=1$. We claim that neither $B^{\beta-2}_{(ii)}\subset \overline{B}_{ng}$ nor $B_{(iii)}\subset \overline{B}_{ng}$. If either is true, then by the same relative Quot scheme argument, a generically globally generated $E\in B^{\beta-2}$ must contain a subsheaf
    $S$ with
    \[
        r(S)=r-1,\quad c_1(S)=c_1-1,\quad h^0(S)=h^0(E),
    \]
    and the canonical evaluation map factors through $S$. On the
    other hand, the image of the canonical evaluation map
    $F\subset E$ has rank $r$, so $F$ cannot be a subsheaf of $S$,
    which is a contradiction. Therefore, the Brill-Noether locus consists of three irreducible components\newline $\overline{B}^{\beta-2}_{(ii)}$, $\overline{B}_{(iii)}$, and $\overline{B}_{ng}$.\qedhere
\end{proof}

\begin{remark}
    We expect stronger versions of both Theorem \ref{main} and the conjecture to hold, where we loosen the constraint on the slope. In particular, it is natural to expect that $B^{\beta-2\alpha}$ is reducible for all choices of $\mu$ that allow both type (ii) and type (iii) semistable sheaves to exist.
\end{remark}

\bibliography{mybib}{}

@misc{raha,
  title         = {Higher rank {Clifford}'s theorem on the smooth quadric},
  author        = {Neelarnab Raha},
  year          = {2025},
  eprint        = {2510.16323},
  archivePrefix = {arXiv},
  primaryClass  = {math.AG},
  url           = {https://arxiv.org/abs/2510.16323},
  note          = {arXiv:2510.16323}
}

@article{chr,
  title   = {{Brill--Noether} theory on {$\mathbb{P}^2$} for bundles with many sections},
  author  = {Izzet Coskun and Jack Huizenga and Neelarnab Raha},
  journal = {International Mathematics Research Notices},
  volume  = {2025},
  number  = {6},
  year    = {2025},
  pages   = {rnaf064},
  doi     = {10.1093/imrn/rnaf064},
  url     = {https://doi.org/10.1093/imrn/rnaf064}
}

@article{gll,
  title    = {Higher rank {Brill--Noether} theory on {$\mathbb{P}^2$}},
  author   = {Gould, Ben and Liu, Yeqin and Lee, Woohyung},
  journal  = {Int. Math. Res. Not.},
  fjournal = {International Mathematics Research Notices. IMRN},
  year     = {2023},
  volume   = {2023},
  number   = {24},
  pages    = {22096--22137},
  doi      = {10.1093/imrn/rnac333},
  issn     = {1073-7928,1687-0247}
}

@book{Hart,
  author    = {Hartshorne, Robin},
  title     = {Algebraic Geometry},
  series    = {Graduate Texts in Mathematics},
  volume    = {52},
  publisher = {Springer},
  address   = {New York},
  year      = {1977},
  isbn      = {978-0-387-90244-9}
}

@book{Huy,
  author    = {Huybrechts, Daniel},
  title     = {{Fourier--Mukai} Transforms in Algebraic Geometry},
  series    = {Oxford Mathematical Monographs},
  publisher = {Oxford Univ. Press},
  address   = {Oxford},
  year      = {2006},
  isbn      = {978-0-19-929686-6}
}

@book{LeP,
  author    = {Le Potier, Joseph},
  title     = {Lectures on Vector Bundles},
  series    = {Cambridge Studies in Advanced Mathematics},
  volume    = {54},
  publisher = {Cambridge University Press},
  address   = {Cambridge},
  year      = {1997},
  isbn      = {0-521-48182-1}
}

@article{Gie,
  author    = {D. Gieseker},
  title     = {On the Moduli of Vector Bundles on an Algebraic Surface},
  journal   = {Annals of Mathematics},
  volume    = {106},
  number    = {1},
  pages     = {45--60},
  publisher = {Annals of Mathematics},
  year      = {1977},
  issn      = {0003486X},
  url       = {http://www.jstor.org/stable/1971157},
  urldate   = {2026-03-24}
}

@article{mar,
  author    = {Masaki Maruyama},
  title     = {{Moduli of stable sheaves, II}},
  volume    = {18},
  journal   = {Journal of Mathematics of Kyoto University},
  number    = {3},
  publisher = {Duke University Press},
  pages     = {557--614},
  year      = {1978},
  doi       = {10.1215/kjm/1250522511},
  url       = {https://doi.org/10.1215/kjm/1250522511}
}

@article{aty,
  author  = {Atiyah, M. F.},
  title   = {Vector Bundles Over an Elliptic Curve},
  journal = {Proceedings of the London Mathematical Society},
  volume  = {s3-7},
  number  = {1},
  pages   = {414--452},
  doi     = {10.1112/plms/s3-7.1.414},
  year    = {1957}
}

@book{HL,
  author    = {Huybrechts, Daniel and Lehn, Manfred},
  title     = {The Geometry of Moduli Spaces of Sheaves},
  edition   = {Second},
  series    = {Cambridge Mathematical Library},
  publisher = {Cambridge Univ. Press},
  address   = {Cambridge},
  year      = {2010},
  isbn      = {978-0-521-13420-0}
}

@article{bra,
  title    = {Cokernel bundles and {Fibonacci} bundles},
  author   = {Maria Chiara Brambilla},
  journal  = {Math. Nachr.},
  fjournal = {Mathematische Nachrichten},
  volume   = {281},
  year     = {2008},
  number   = {4},
  pages    = {499--516},
  issn     = {0025-584X,1522-2616}
}

@article{Dre86,
  author   = {Dr{\'e}zet, J.-M.},
  journal  = {Mathematische Annalen},
  pages    = {25--48},
  title    = {Fibr{\'e}s exceptionnels et suite spectrale de {Beilinson} g{\'e}n{\'e}ralis{\'e}e sur {$\mathbb{P}^2(\mathbb{C})$}},
  volume   = {275},
  year     = {1986}
}

@article{gh80,
  author    = {Phillip Griffiths and Joseph Harris},
  title     = {{On the variety of special linear systems on a general algebraic curve}},
  volume    = {47},
  journal   = {Duke Mathematical Journal},
  number    = {1},
  publisher = {Duke University Press},
  pages     = {233--272},
  year      = {1980},
  doi       = {10.1215/S0012-7094-80-04717-1},
  url       = {https://doi.org/10.1215/S0012-7094-80-04717-1}
}

@article{laz,
  author    = {W. Fulton and R. Lazarsfeld},
  title     = {{On the connectedness of degeneracy loci and special divisors}},
  volume    = {146},
  journal   = {Acta Mathematica},
  number    = {3-4},
  publisher = {Institut Mittag-Leffler},
  pages     = {271--283},
  year      = {1981},
  doi       = {10.1007/BF02392466},
  url       = {https://doi.org/10.1007/BF02392466}
}

@article{Gie82,
  author   = {Gieseker, D.},
  journal  = {Inventiones mathematicae},
  pages    = {251--275},
  title    = {Stable Curves and Special Divisors: {Petri}'s Conjecture},
  url      = {http://eudml.org/doc/142880},
  doi      = {10.1007/BF01389394},
  volume   = {66},
  year     = {1982}
}

@article{EH,
  author    = {Eisenbud, David and Harris, Joe},
  title     = {Irreducibility and monodromy of some families of linear series},
  journal   = {Annales scientifiques de l'\'Ecole Normale Sup\'erieure},
  pages     = {65--87},
  year      = {1987},
  publisher = {Elsevier},
  volume    = {Ser. 4, 20},
  number    = {1},
  doi       = {10.24033/asens.1524},
  mrnumber  = {88e:14034},
  zbl       = {0625.14013},
  language  = {en},
  url       = {https://numdam.org/articles/10.24033/asens.1524/}
}

@incollection{gm09,
  title     = {{Brill--Noether} theory for stable vector bundles},
  author    = {Grzegorczyk, Ivona and Teixidor i Bigas, Montserrat},
  booktitle = {Moduli spaces and vector bundles},
  series    = {London Math. Soc. Lecture Note Ser.},
  volume    = {359},
  pages     = {29--50},
  publisher = {Cambridge Univ. Press, Cambridge},
  year      = {2009},
  isbn      = {978-0-521-73471-4}
}

@article{new22,
  title    = {Higher rank {Brill--Noether} theory and coherent systems: Open questions},
  author   = {Peter Newstead},
  journal  = {Proyecciones},
  fjournal = {Proyecciones. Journal of Mathematics},
  volume   = {41},
  year     = {2022},
  number   = {2},
  pages    = {449--480},
  issn     = {0716-0917,0717-6279}
}

@incollection{GH94,
  author    = {Lothar G{\"o}ttsche and Andr{\'e} Hirschowitz},
  title     = {Weak {Brill--Noether} for vector bundles on the projective plane},
  booktitle = {Algebraic Geometry ({Catania}, 1993/{Barcelona}, 1994)},
  series    = {Lecture Notes in Pure and Appl. Math.},
  volume    = {200},
  publisher = {Dekker},
  address   = {New York},
  year      = {1998},
  pages     = {63--74}
}

@article{HiL93,
  author  = {Hirschowitz, Andr{\'e} and Laszlo, Yves},
  title   = {Fibr{\'e}s g{\'e}n{\'e}riques sur le plan projectif},
  journal = {Mathematische Annalen},
  volume  = {297},
  number  = {1},
  year    = {1993},
  pages   = {85--102},
  doi     = {10.1007/BF01459489}
}

@incollection{CH18,
  author    = {Izzet Coskun and Jack Huizenga},
  title     = {Weak {Brill--Noether} for rational surfaces},
  booktitle = {Local and Global Methods in Algebraic Geometry},
  series    = {Contemp. Math.},
  volume    = {712},
  publisher = {Amer. Math. Soc.},
  address   = {Providence, RI},
  year      = {2018},
  pages     = {81--104}
}

@article{CH20,
  author  = {Izzet Coskun and Jack Huizenga},
  title   = {{Brill--Noether} theorems and globally generated vector bundles on {Hirzebruch} surfaces},
  journal = {Nagoya Math. J.},
  volume  = {238},
  year    = {2020},
  pages   = {1--36}
}

@incollection{CHN24,
  author    = {Izzet Coskun and Jack Huizenga and Howard Nuer},
  title     = {The {Brill--Noether} theory of the moduli spaces of sheaves on surfaces},
  booktitle = {Moduli Spaces and Vector Bundles---New Trends},
  series    = {Contemp. Math.},
  volume    = {803},
  publisher = {Amer. Math. Soc.},
  address   = {Providence, RI},
  year      = {2024},
  pages     = {103--151}
}

@article{CNY23,
  author  = {Izzet Coskun and Howard Nuer and Kota Yoshioka},
  title   = {The cohomology of the general stable sheaf on a {K3} surface},
  journal = {Adv. Math.},
  volume  = {426},
  year    = {2023},
  pages   = {109102},
  note    = {85 pp.}
}

@article{CNY24,
  author  = {Izzet Coskun and Howard Nuer and K{\=o}ta Yoshioka},
  title   = {Weak {Brill--Noether} on abelian surfaces},
  journal = {Selecta Mathematica},
  year    = {2025},
  volume  = {31},
  pages   = {48},
  doi     = {10.1007/s00029-025-01044-7}
}

@article{LZ24,
  author    = {Levine, Daniel and Zhang, Shizhuo},
  title     = {{Brill--Noether} and existence of semistable sheaves for del {Pezzo} surfaces},
  journal   = {Annales de l'Institut Fourier},
  pages     = {1189--1227},
  year      = {2024},
  publisher = {Association des Annales de l{\textquoteright}institut Fourier},
  volume    = {74},
  number    = {3},
  doi       = {10.5802/aif.3619},
  mrnumber  = {4770341},
  zbl       = {07877210},
  url       = {https://aif.centre-mersenne.org/articles/10.5802/aif.3619/}
}

@article{Hirz,
  title   = {Existence of semistable sheaves on {Hirzebruch} surfaces},
  author  = {Izzet Coskun and Jack Huizenga},
  journal = {Advances in Mathematics},
  volume  = {381},
  year    = {2021},
  pages   = {107636},
  doi     = {10.1016/j.aim.2021.107636},
  url     = {https://doi.org/10.1016/j.aim.2021.107636}
}

@article{Yuan18,
  author  = {Yuan, Yao},
  title   = {Motivic measures of moduli spaces of 1-dimensional sheaves on rational surfaces},
  journal = {Communications in Contemporary Mathematics},
  volume  = {20},
  number  = {3},
  year    = {2018},
  pages   = {1750019},
  doi     = {10.1142/S0219199717500195}
}

@misc{Stacks,
  author       = {The {Stacks project authors}},
  title        = {The {Stacks} project},
  howpublished = {\url{https://stacks.math.columbia.edu}},
  year         = {2026}
}

@book{BV,
  author    = {Bruns, Winfried and Vetter, Udo},
  title     = {Determinantal Rings},
  series    = {Lecture Notes in Mathematics},
  volume    = {1327},
  publisher = {Springer-Verlag},
  address   = {Berlin},
  year      = {1988},
  doi       = {10.1007/BFb0080378}
}
\bibliographystyle{amsalpha}

\end{document}